\documentclass[reqno,twoside,11pt,english]{amsart}
\usepackage{amsmath,amsfonts,amssymb,amsthm,epsfig}
\usepackage{comment}
\usepackage{xcolor}
\usepackage[final,colorlinks,linkcolor=blue,anchorcolor=black,citecolor=blue]{hyperref}
\usepackage{graphicx,titletoc,epsf,latexsym,amsxtra,bbm,float}
\usepackage{mathtools,mathrsfs}
\usepackage{enumitem}
\setlist[enumerate,1]{align=right,leftmargin=2em,labelwidth=1.6em,
 labelsep=.4em,labelindent=0pt}
\newcommand{\itemeqnum}[1]{\refstepcounter{equation}\label{#1}\hfill\textup{(\theequation)}}

\allowdisplaybreaks
\numberwithin{equation}{section}

\newtheorem{theorem}{Theorem}[section]

\newtheorem{corollary}[theorem]{Corollary}

\newtheorem{definition}[theorem]{Definition}

\newtheorem{lemma}[theorem]{Lemma}

\newtheorem{proposition}[theorem]{Proposition}

\newtheorem*{remark*}{Remark}

\theoremstyle{definition}

\newcommand{\R}{\mathbb R}
\newcommand{\HH}{\mathcal H}
\newcommand{\Om}{\Omega}
\newcommand{\eps}{\varepsilon}
\newcommand{\Ls}{\mathcal L_s}

\newcommand{\Sing}{\operatorname{Sing}}
\newcommand{\dist}{\operatorname{dist}}
\newcommand{\loc}{\mathrm{loc}}
\newcommand{\Per}{\operatorname{Per}}
\newcommand{\Lip}{\operatorname{Lip}}
\newcommand{\supp}{\operatorname{supp}}
\newcommand{\nE}{\mathbf n_E}
\newcommand{\nn}{\mathbf n}

\newcommand{\bx}{\mathbf x}

\newcommand{\Th}{\widehat\Theta}

\newcommand{\DSV}{\cite{ref20}}
\newcommand{\MSW}{\cite{ref26}}

\newcommand{\CStwo}{\cite{ref7}}

\hypersetup{pdftitle={Improvement of flatness for stationary nonlocal minimal surfaces - V341},
 pdfsubject={Revised proofs and preliminary results},pdfauthor={Kelei Wang and Yuying Wang}}
\title[Improvement of flatness for stationary nonlocal surfaces]{Improvement of flatness for stationary nonlocal minimal surfaces}
\author[]{Kelei Wang and Yuying Wang}
\address{School of Mathematics and Statistics, Wuhan University, Wuhan 430072, China}
\email{wangkelei@whu.edu.cn}
\address{School of Mathematics and Statistics, Wuhan University, Wuhan 430072, China}
\email{yuyingwang@whu.edu.cn}
\date{}
\begin{document}
\begin{abstract}
In this paper, we study local regularity and improvement of flatness for stationary
nonlocal minimal surfaces. By combining the $L^2$-approximation and
Reifenberg method of Naber and Valtorta \cite{ref28} with a variational
blow-up argument, we prove quantitative decay of the density excess,
height and tilt under the half-space density condition.
We then prove that the boundary is smooth near every point admitting a tangent
half-space, and that this half-space is unique.
We also prove a density gap for stationary cones and use it to establish
an $\varepsilon$-regularity theorem.
\end{abstract}
\maketitle
\setcounter{tocdepth}{2}
{\small
\par
\linespread{1.0}\selectfont\tableofcontents}
\bigskip

\section{Introduction}\label{intro}
\subsection{Background.}\label{background}
In the classical theory, minimal surfaces arise as boundaries of sets
minimizing perimeter, and the regularity of these boundaries is a
central question in geometric analysis. A fundamental regularity result is
De Giorgi's theorem \cite{refdegiorgi} that sufficiently flat minimizing
boundaries are smooth. More generally, the regularity of minimal surfaces has been studied
under minimality, stability, and stationarity assumptions; see
\cite{refallard,refgiusti,ref25,refnvvar,refssstable,refss}.

While the classical perimeter measures the area of an interface,
the fractional perimeter accounts for long-range interactions between
the two phases. Such nonlocal energies arise in models of surface
tension and were studied by Visintin \cite{refvisintin}.
In this framework, Caffarelli, Roquejoffre and Savin \cite{ref8} developed a regularity
theory for sets minimizing the fractional perimeter, proving that
sufficiently flat boundaries are of class $C^{1,\alpha}$. Figalli and Valdinoci \cite{ref23} subsequently showed that
a Lipschitz boundary is already sufficient to obtain smoothness.
More recently, Dipierro, Savin, Valdinoci and Villa \cite{ref38}
extended the regularity of sufficiently flat boundaries to almost
minimizers, using Euler--Lagrange inequalities at small scales.
In addition, Savin and Valdinoci \cite{ref31} proved that every nontrivial
nonlocal minimizing cone in dimension two is a half-plane, ruling out
singularities for planar minimizers.
For nonlocal minimizers, Caffarelli and Valdinoci \cite{ref13,ref14}
also obtained density estimates and improvement of flatness with constants
that remain uniform as the fractional order approaches the classical limit.

The fractional Allen--Cahn equation models phase transitions with
nonlocal interactions and is closely related to nonlocal minimal
surfaces. For $s\in(0,\tfrac12)$ and a double-well potential $W$,
we consider
\[
 (-\Delta)^s v_\varepsilon
 +\varepsilon^{-2s}W'(v_\varepsilon)=0,
\]
where $(-\Delta)^s$ denotes the fractional Laplacian, defined for
$\varphi\in C_c^\infty(\R^n)$ by
\begin{equation}\label{fraclapintro}
 (-\Delta)^s\varphi(x)=\gamma_{n,s}\operatorname{p.v.}
 \int_{\R^n}\frac{\varphi(x)-\varphi(y)}{|x-y|^{n+2s}}\,dy,
\end{equation}
with $\gamma_{n,s}:=s2^{2s}\Gamma((n+2s)/2)/(\pi^{n/2}\Gamma(1-s))$
and $\operatorname{p.v.}$ denoting the Cauchy principal value,
see \cite{ref26}.
\par

Layer solutions of the fractional Allen--Cahn equation were studied
by Cabré and Solà-Morales \cite{refcsm} for the half-Laplacian
and by Cabré and Sire \cite{ref6,ref7} for general fractional powers.
For the level sets of solutions, Dipierro, Serra and Valdinoci
\cite{ref20} proved improvement of flatness and deduced one-dimensional
symmetry for entire solutions with asymptotically flat level sets.
The relation between the corresponding energies and the fractional
perimeter was established by Savin and Valdinoci \cite{refsvgamma}.
They proved that, for $0<s<\tfrac12$, these energies
$\Gamma$-converge to the fractional perimeter as $\varepsilon$ tends
to zero.

For general critical points of these energies, Millot, Sire and Wang
\cite{ref26} proved convergence to stationary nonlocal minimal surfaces.
Their result gives convergence of both the energies and the interfaces
under a uniform energy bound and suitable assumptions on the exterior
data.
Building on this work, Wang, Wei and Wu
\cite{ref34} subsequently proved rectifiability and local
$(n-1)$-dimensional Hausdorff measure bounds for stationary nonlocal
minimal surfaces. In this paper, we study
their local smoothness and quantitative flatness near regular points,
see Definition~\ref{old12}.

We next recall the fractional perimeter and the definition of
stationarity. Let $n\ge2$, $0<s<\tfrac12$ and $a:=1-2s$.
For disjoint measurable sets $A,B\subset\R^n$, define
\[
 L_{2s}(A,B):=\int_A\int_B\frac{dx\,dy}{|x-y|^{n+2s}}.
\]
The fractional perimeter of $E\subset\R^n$ in an open set $O$ is
\cite{ref8}
\[
 P_{2s}(E,O):=L_{2s}(E\cap O,E^c)+L_{2s}(E\setminus O,E^c\cap O).
\]
We consider sets of locally finite fractional perimeter in $\Omega$,
that is, $P_{2s}(E,O)<\infty$ for every bounded Lipschitz open set
$O\Subset\Omega$. Our main concern is stationary nonlocal minimal
surfaces, defined as follows.

\begin{definition}[{\cite{ref26}}]\label{old11}
Let $\Omega\subset\R^n$ be open and let $E\subset\R^n$ be a Borel
set of locally finite fractional perimeter in $\Omega$.
We say that $E$ is stationary in $\Omega$ if, for every bounded smooth
open set $O\Subset\Omega$ and every $X\in C_c^1(O;\R^n)$,
\begin{equation}\label{e002}
 \delta P_{2s}(E)[X]
 :=\left.\frac{d}{d\tau}P_{2s}(\varphi_\tau(E),O)\right|_{\tau=0}=0,
\end{equation}
where $\varphi_\tau$ is the flow of $X$.
The boundary $\partial E\cap\Omega$ is then called a stationary
nonlocal $2s$-minimal surface.
\end{definition}

The flatness statements concern $\partial E$. To make this boundary
independent of changes to $E$ on sets of measure zero, we use the
representative in \cite{ref8}, characterized by
\begin{equation*}
 x\in\partial E\quad\Longleftrightarrow\quad
 0<|E\cap D_r(x)|<|D_r(x)|\quad\text{for every }r>0.
\end{equation*}
\subsection{Main results.}\label{mainres}
Our main results establish local smoothness, uniqueness of the tangent
half-space and quantitative improvement of flatness at regular points. We also prove decay estimates for the density
excess, height and tilt when the density equals that of a half-space
at every boundary point.
We begin by recalling the definitions of a tangent half-space and a regular point, see \cite{ref8}.

\begin{definition}[{\cite{ref8}}]\label{old12}
Let $p\in\partial E\cap\Omega$. A half-space $H$ with
$0\in\partial H$ is called a tangent half-space to $E$ at $p$ if,
for some sequence $r_j\downarrow0$,
\[
 \chi_{(E-p)/r_j}\longrightarrow\chi_H
 \qquad\text{in }L^1_{\loc}(\R^n).
\]
We call $p$ a regular point of $\partial E$ if such an $H$ exists.
\end{definition}

\begingroup

Our main regularity result is the following.\par

\begin{theorem}\label{main}
Let $E\subset\R^n$ be stationary in an open set $\Omega$ and have
locally finite fractional perimeter in $\Omega$. Suppose that
$p\in\partial E\cap\Omega$ is a regular point.
\begin{enumerate}
\item[{(i)}] The boundary $\partial E$ is a smooth embedded graph near $p$,
and the tangent half-space at $p$ is unique.
\item[{(ii)}] For every $\alpha\in(0,2s)$, there exist
$
 \rho_\alpha>0,  C_\alpha=C(n,s,\alpha),
$
and unit vectors $(\nu_j)_{j\ge0}$ such that, for every $j\ge0$,
\begin{align}
 \sup_{x\in\partial E\cap D_{\rho_\alpha2^{-j}}(p)}
   |(x-p)\cdot\nu_j|
   &\le C_\alpha\rho_\alpha2^{-j(1+\alpha)},\label{e006}\\
 |\nu_{j+1}-\nu_j|&\le C_\alpha2^{-j\alpha}.\label{e007}
\end{align}
The limiting unit normal vector $\nu(p)=\lim_{j\to\infty}\nu_j$ satisfies,
for every $0<r\le\rho_\alpha$,
\begin{equation}\label{e008}
 \sup_{x\in\partial E\cap D_r(p)}|(x-p)\cdot\nu(p)|
 \le C_\alpha r\left(\frac r{\rho_\alpha}\right)^\alpha.
\end{equation}

\end{enumerate}
\end{theorem}
\endgroup

Caffarelli, Roquejoffre and Savin \cite{ref8} proved
$C^{1,\alpha}$ regularity near regular points for minimizing sets,
and the higher regularity estimates in \cite{ref2} then yield smoothness.
Related quantitative flatness results for stable sets were
obtained by Cinti, Serra and Valdinoci \cite{refcsv}. They established
classical perimeter bounds and estimates for the volume of the symmetric
difference with a half-space, and used these estimates to prove rigidity
in low dimensions.
In this paper, Theorem~\ref{main} establishes smoothness near regular
points of stationary sets together with the quantitative height and
normal estimates \eqref{e006}--\eqref{e008}. Our proof combines
the Reifenberg method of Naber and Valtorta \cite{ref28} with a
variational blow-up argument.

\begingroup

A main step in the proof of Theorem~\ref{main} is the following
quantitative decay estimate for the density excess, height and tilt. Here $\Theta_E(q,r)$
is the extension energy density at scale $r$, $\Theta_E(q)$ denotes
the limiting density at $q$, and $\theta_{n,s}$ is the density of a half-space,
see Section~\ref{extpre} for the precise definitions.

\begin{theorem}\label{decay}
Let $E$ be stationary in $\Omega$ and have locally finite fractional
perimeter. Assume that, for every $q\in\partial E\cap\Omega$,
\begin{equation}\label{e014}
 \Theta_E(q)=\theta_{n,s}.
\end{equation}
Then $E$ has locally finite classical perimeter in $\Omega$.
For every $K\Subset\Omega$ and
$\beta\in(0,2s)$, there exist $r_{K,\beta}>0$ and $C_{K,\beta}<\infty$
such that, for each $q\in\partial E\cap K$ and $0<r<r_{K,\beta}$,
there is $\nu_{q,r}\in\mathbb S^{n-1}$ with the following properties.
\begin{enumerate}
\item[{(i)}] Density decay
\begin{equation}\label{e016}
 0\le\Theta_E(q,r)-\theta_{n,s}\le C_{K,\beta}r^{2\beta}.
\end{equation}
\item[{(ii)}] Height estimate
\begin{equation}\label{e017}
 \sup_{y\in\partial E\cap D_r(q)}|(y-q)\cdot\nu_{q,r}|
 \le C_{K,\beta}r^{1+\beta}.
\end{equation}
\item[{(iii)}] Tilt estimate
\begin{equation}\label{e018}
 \int_{\partial^*E\cap D_r(q)}(1-\nu_E\cdot\nu_{q,r})\,d\HH^{n-1}
 \le C_{K,\beta}r^{n-1+2\beta},
\end{equation}
where $\nu_E$ is the measure-theoretic exterior unit normal vector to $E$.
\end{enumerate}
\end{theorem}
\endgroup

For minimizing nonlocal surfaces,
Caffarelli, Roquejoffre and Savin \cite{ref8} prove improvement of flatness
using a Harnack inequality and viscosity inequalities. Similarly,
Dipierro, Serra and Valdinoci \cite{ref20} prove improvement of flatness
for nonlocal phase transitions, using barriers to establish an improvement
of oscillation estimate for the level sets. Here, we take a different
approach by combining the $L^2$-approximation and Reifenberg method of
Naber and Valtorta \cite{ref28} with a variational blow-up argument to
establish the density decay in Theorem~\ref{decay}. We then use this decay
to prove regularity and improvement of flatness.
\par

The first step in proving Theorem~\ref{decay} is to obtain geometric
estimates from the density excess. Under the half-space density condition,
we combine the weighted monotonicity formula with the perimeter bounds
of Wang, Wei and Wu \cite{ref34} to establish the $L^2$-approximation
estimate in Lemma~\ref{betabound}. This estimate controls the distance
of the boundary from approximating planes in $L^2$. Combining it with
the Reifenberg construction of Naber and Valtorta \cite{ref28} then gives the height
and tilt bounds in Theorem~\ref{heighttilt}. An advantage of this combination is
that the geometric construction uses the unweighted perimeter measure
on the boundary and needs no adjustment as $s$ varies in $(0,1/2)$.
\par

With these height and tilt bounds, we next construct integrated heights
from vertical slices, following the rearrangement of Cozzi and
Lombardini \cite{ref16}. This construction allows a slice to cross the
boundary more than once and does not require a graph representation.
We use the first-variation identity to derive a weak equation for these
heights, and the tilt excess controls the error terms arising from
additional crossings.
\par

We then use these heights in a variational blow-up argument inspired by
Wang \cite{ref35}. A key step is to show that their normalized limit is
fractional harmonic, as proved in Lemma~\ref{affine}.
Analogous conclusions were obtained in \cite{ref8} for
nonlocal minimal surfaces and in \cite{ref20} for
nonlocal phase transitions. Those proofs use locally uniform convergence
of the rescaled interfaces to a graph and viscosity inequalities to
identify the limiting equation. Here, we derive this equation from the weak height equation. More precisely,
the normalized integrated heights converge in $L^1_{\loc}$ and the error
terms vanish, giving a fractional harmonic limit. Then the growth bound and the Liouville theorem in \cite{ref8}
imply that the limit is affine. Finally, a comparison with the
corresponding half-space, together with a tail estimate and a quadratic
expansion of the energy, yields the density decay in Theorem~\ref{decay}.
\par

To pass from Theorem~\ref{decay} to Theorem~\ref{main}, we first use the
decay estimates to prove smoothness under the half-space density
condition in Theorem~\ref{densone}. We use this regularity result to
prove the density gap for stationary cones in Theorem~\ref{conegap}.
The gap then yields the single-scale regularity criterion in
Theorem~\ref{criterion}. We use this criterion to verify the half-space
density condition near each regular point and apply Theorem~\ref{decay}
in this neighborhood.
Finally, we prove the improvement of flatness in Theorem~\ref{flatness}
and iterate it to obtain the quantitative estimates in Theorem~\ref{main}.
\par

The paper is organized as follows. In Section~\ref{prelim}, we collect
the preliminary results on the extension, $BV$ functions and the
half-space density condition. Section~\ref{heights} is devoted to
the height and tilt estimates. In Section~\ref{graphsec}, we construct
the Lipschitz approximation and derive the weak height equation.
The energy estimates in Section~\ref{energysec} then allow us to
complete the proof of Theorem~\ref{decay} in Section~\ref{decaysec}.
Finally, in Section~\ref{regsec}, we prove local regularity, the density
gap for stationary cones and improvement of flatness, and complete
the proof of Theorem~\ref{main}.

\medskip
{\bf Notation.} We use the following conventions.
\par\nopagebreak[4]
$\bullet$ We set $\bx=(x,z)\in\R^{n+1}_+$ and
$x=(x',x_n)=(x',r)\in\R^{n-1}\times\R$, and identify
$\R^n$ with $\R^n\times\{0\}$.

$\bullet$ $B_R(\bx)$, $D_R(p)$ and $B'_R(p')$ denote balls in
$\R^{n+1}$, $\R^n$ and $\R^{n-1}$, respectively, and
$B_R^+(p)=B_R((p,0))\cap\R^{n+1}_+$.
The center is omitted when it is the origin.

$\bullet$ We set
\[
 C_R=B'_R\times(-R,R),\qquad
 \mathcal S_u=\{(x',r):r<u(x')\},
\]
and use $H=\{x_n<0\}$ and $e_n=(0,\ldots,0,1)$.

$\bullet$ For sets of locally finite classical perimeter,
$\partial^*E$ denotes the reduced boundary, $\nu_E$ the exterior
unit normal vector, and $\mu=|D\chi_E|$ the perimeter measure.

$\bullet$ Constants denoted by $C$ may change from line to line.
Additional dependence is indicated by subscripts or parentheses.

\section{Preliminaries}\label{prelim}
In this section, we collect the extension formulas, compactness
results and $BV$ estimates used below. Using these results, we then derive
qualitative flatness and perimeter bounds under the half-space density condition.

\subsection{Extension energy and stationary sets.}\label{extpre}
\leavevmode We recall the fractional harmonic extension of Caffarelli and
Silvestre \cite{refcs}, with the normalization of
\cite{ref26}.
More precisely, the fractional Poisson kernel on $\R^{n+1}_+$ is
\[
 \mathbf K_{n,s}(x,z):=\sigma_{n,s}
 \frac{z^{2s}}{(|x|^2+z^2)^{(n+2s)/2}},
\]
where $\sigma_{n,s}:=\Gamma((n+2s)/2)/(\pi^{n/2}\Gamma(s))$ is chosen so that
$\int_{\R^n}\mathbf K_{n,s}(x,z)\,dx=1$ for every $z>0$.
For $v\in L^\infty(\R^n)$, its fractional harmonic extension is
\[
 v^e(x,z):=\int_{\R^n}\mathbf K_{n,s}(x-y,z)v(y)\,dy.
\]
This extension satisfies
\[
 \begin{cases}
 \operatorname{div}(z^a\nabla v^e)=0&\text{in }\R^{n+1}_+,\\
 v^e=v&\text{on }\R^n,
 \end{cases}
\]
with the boundary value attained at every Lebesgue point of $v$.
It also satisfies
\[
 \|v^e\|_{L^\infty(\R^{n+1}_+)}\le\|v\|_{L^\infty(\R^n)}.
\]
For a measurable set $E\subset\R^n$, we set
\[
 v_E:=\chi_E-\chi_{E^c}
\]
and denote its fractional harmonic extension by $v_E^e$.
In particular, $|v_E^e|\le1$ in $\R^{n+1}_+$.
\par

For $m\ge1$ and $0<\sigma<1$, we define $H^\sigma(\R^m)$ as the space of functions $f\in L^2(\R^m)$ satisfying
\[
 [f]_{H^\sigma(\R^m)}^2
 :=\frac{\gamma_{m,\sigma}}2
 \iint_{\R^m\times\R^m}
 \frac{|f(x)-f(y)|^2}{|x-y|^{m+2\sigma}}\,dx\,dy<\infty.
\]
We use the norm
$\|f\|_{H^\sigma(\R^m)}^2=\|f\|_{L^2(\R^m)}^2+[f]_{H^\sigma(\R^m)}^2$.
\par

Let $G\subset\R^{n+1}_+$ be open, and we define $H^1(G,z^a\,d\bx)$ as the space of functions $u$ with weak gradient
$\nabla u$ satisfying
\[
 \int_G z^a\bigl(|u|^2+|\nabla u|^2\bigr)\,d\bx<\infty,
\]
see \cite{ref26}. For $u\in H^1(G,z^a\,d\bx)$, we define the weighted Dirichlet energy by
\[
 \mathbf E(u,G):=\frac{d_s}{2}\int_G z^a|\nabla u|^2\,d\bx,
\]
where $d_s:=2^{2s-1}\Gamma(s)/\Gamma(1-s)$.
If $w\in H^1(\R^{n+1}_+,z^a\,d\bx)$ has compact support in
$\overline{\R^{n+1}_+}$ and trace $f$ on $\R^n$, then the weighted trace
inequality \cite{ref26} gives
\begin{equation}\label{exttrace}
 \frac{\gamma_{n,s}}2
 \iint_{\R^n\times\R^n}
 \frac{|f(x)-f(y)|^2}{|x-y|^{n+2s}}\,dx\,dy
 \le d_s\int_{\R^{n+1}_+}z^a|\nabla w|^2\,d\bx.
\end{equation}

If $E$ has locally finite fractional perimeter in $\Omega$, then
$v_E^e$ has finite weighted energy locally up to $\Omega$,
see \cite[Lemma~2.10]{ref26}. Following \cite{ref26},
for $p\in\Omega$ and $D_r(p)\Subset\Omega$, we define the density by
\begin{equation}\label{denscale}
 \Theta_E(p,r):=
 \frac{\mathbf E(v_E^e,B_r^+(p))}{r^{n-2s}}.
\end{equation}
For stationary $E$, the monotonicity formula in
Proposition~\ref{monotone} ensures that the limiting density exists,
and we write
\begin{equation}\label{denspoint}
 \Theta_E(p):=\lim_{r\downarrow0}\Theta_E(p,r).
\end{equation}
For a half-space $H$ with $0\in\partial H$, we set
\begin{equation}\label{denshalf}
 \theta_{n,s}:=\mathbf E(v_H^e,B_1^+)=\Theta_H(0,r)
\end{equation}
for every $r>0$. The value $\theta_{n,s}$ is independent of the choice
of $H$. Using this half-space value to normalize the densities, we write
\[
 \Th_E(p,r):=\frac{\Theta_E(p,r)}{\theta_{n,s}},\qquad
 \Th_E(p):=\frac{\Theta_E(p)}{\theta_{n,s}}.
\]
Thus $\Th_H(0,r)=1$. For the rescaled set $E_{q,\rho}:=(E-q)/\rho$,
the extension and density satisfy
\[
 v_{E_{q,\rho}}^e(x,z)=v_E^e(q+\rho x,\rho z),\qquad
 \Theta_{E_{q,\rho}}(0,R)=\Theta_E(q,\rho R).
\]

We next recall the monotonicity, compactness and tangent-cone results
of Millot, Sire and Wang \cite{ref26}.
\begin{proposition}[Monotonicity formula, {\cite[Lemma~6.2]{ref26}}]\label{monotone}
Let $E$ be stationary in $\Omega$, $q\in\Omega$, and $D_R(q)\Subset\Omega$.
For every $0<r<R$,
\begin{equation}\label{e023}
 \Theta_E(q,R)-\Theta_E(q,r)
 =d_s\int_{B_R^+(q)\setminus B_r^+(q)}
 \frac{z^a| (x-q,z)\cdot\nabla v_E^e|^2}{|(x-q,z)|^{n+2-2s}}\,d\bx.
\end{equation}
In particular, $r\mapsto\Theta_E(q,r)$ is nondecreasing.
\end{proposition}

For sequences of sets stationary with respect to the fractional
perimeter, local energy bounds give compactness of the sets and strong
convergence of their extensions.

\begin{proposition}[Compactness, {\cite[Theorem~6.7]{ref26}}]\label{extcompact}
Let $R_j\to\infty$, and let $E_j$ have locally finite fractional
perimeter and be stationary in $D_{R_j}$. Assume that
\[
 \limsup_{j\to\infty}\mathbf E(v_{E_j}^e,B_R^+)<\infty
\]
for every $R>0$. Then, after passing to a subsequence, there exists $F\subset\R^n$
such that
\begin{enumerate}
\item[{(i)}] $F$ is stationary in $\R^n$, has locally finite fractional
perimeter, and
\[
 \chi_{E_j}\longrightarrow\chi_F\quad\text{in }L^1_{\loc}(\R^n).
\]
\item[{(ii)}] For every $R>0$,
\[
 v_{E_j}^e\longrightarrow v_F^e
 \quad\text{strongly in }H^1(B_R^+,z^a\,d\bx).
\]
\end{enumerate}
\end{proposition}

Under the same hypotheses, the boundaries also converge locally
in Hausdorff distance.
\begin{corollary}[{\cite[Corollary~6.10]{ref26}}]\label{bdyconv}
Let $E_j$ and $F$ be as in Proposition~\ref{extcompact}. For every
$R,\delta>0$ and all sufficiently large $j$,
\[
 \begin{aligned}
 \partial E_j\cap\overline{D_R}
     &\subset\{x:\dist(x,\partial F)<\delta\},\\
 \partial F\cap\overline{D_R}
     &\subset\{x:\dist(x,\partial E_j)<\delta\}.
 \end{aligned}
\]
\end{corollary}

The following proposition describes the tangent cones and their
densities, see \cite[Lemmas~6.11, 6.13 and~6.16]{ref26} and
\cite[Lemma~6.22]{ref26}. We call a cone nontrivial if both phases
have positive measure.
\begin{proposition}[{\cite{ref26}}]\label{tancones}
Let $E$ be stationary in $\Omega$ and have locally finite fractional
perimeter. Then the following hold.
\begin{enumerate}
\item[{(i)}] For every $p\in\partial E\cap\Omega$ and every sequence
$r_j\downarrow0$, there exist a subsequence and a nontrivial stationary
cone $C$ such that, with $E_j=(E-p)/r_j$,
\[
 \begin{aligned}
 \chi_{E_j}&\longrightarrow\chi_C
     &&\text{in }L^1_{\loc}(\R^n),\\
 v_{E_j}^e&\longrightarrow v_C^e
     &&\text{strongly in }H^1(B_R^+,z^a\,d\bx),\\
 \partial E_j&\longrightarrow\partial C
     &&\text{locally in Hausdorff distance},
 \end{aligned}
\]
where $R>0$ is arbitrary. The density of $C$ satisfies
\[
 \Theta_C(0,r)=\Theta_C(0)=\Theta_E(p)
\]
for every $r>0$, and $v_C^e$ is $0$-homogeneous, i.e.,
\[
 v_C^e(\lambda\bx)=v_C^e(\bx)
\]
for all $\lambda>0$ and $\bx\in\R^{n+1}_+$.
\item[{(ii)}] Every nontrivial stationary cone $C$ satisfies
\[
 \Theta_C(0)\ge\theta_{n,s}.
\]
Equality holds if and only if $C$ is a half-space.
\end{enumerate}
\end{proposition}

\subsection{\texorpdfstring{$BV$}{BV} functions and perimeter estimates.}\label{bvprelim}
\leavevmode{}We next recall the $BV$ formulas used to construct the height functions
and estimate their variation and the perimeter. We also use $BV$
compactness and lower semicontinuity when passing to limits,
see \cite{ref1}.

For $f\in BV(U)$ with $U\subset\R^m$ open, we write $Df$ for the
distributional derivative of $f$ and $|Df|$ for the total variation of $Df$.
The classical perimeter of $E$ in $U$ is denoted by
$\Per(E,U)=|D\chi_E|(U)$, and we set $\Per(E)=\Per(E,\R^m)$.
\par
For a set $E$ of locally finite classical perimeter in $\Omega$, the
structure theorem and Gauss--Green formula give
\begin{equation}\label{bvstruct}
 D\chi_E=-\nu_E\HH^{n-1}\llcorner\partial^*E
\end{equation}
and, for $X\in C_c^1(\Omega;\R^n)$,
\begin{equation}\label{gaussgreen}
 \int_E\operatorname{div}X\,dx
 =\int_{\partial^*E}X\cdot\nu_E\,d\HH^{n-1}.
\end{equation}
The relative isoperimetric inequality \cite{ref25} gives
\begin{equation}\label{bvisoper}
 \min\{|E\cap D_r(q)|,|E^c\cap D_r(q)|\}^{(n-1)/n}
 \le C_n|D\chi_E|(D_r(q))
\end{equation}
for every $D_r(q)\Subset\Omega$.

For the height construction, we also need the slicing formula along
vertical lines. Let $V\subset\R^{n-1}$ be open and let $I$ be an interval.
If $E$ has finite perimeter in $V\times I$, the slicing theorem gives
\begin{equation}\label{bvslicing}
 \int_{V\times I}\phi(x',r)\,dD_n\chi_E
 =\int_V\int_I\phi(x',r)\,dD\chi_{E_{x'}}(r)\,dx'
\end{equation}
for every $\phi\in C_c(V\times I)$, where $E_{x'}=\{r:(x',r)\in E\}$.

For the resulting height functions, we measure the area of the
subgraph relative to a horizontal plane. For $f\in BV(V)$, we set
$Df=\nabla f\,dx'+D^{\mathrm{sing}}f$ and define its area excess by
\begin{equation}\label{bvarea}
 \mathcal A(f;V):=
 \int_V\bigl(\sqrt{1+|\nabla f|^2}-1\bigr)\,dx'
 +|D^{\mathrm{sing}}f|(V),
\end{equation}
and write $\mathcal A(f)=\mathcal A(f;\R^{n-1})$.
When $V$ is bounded, the subgraph area formula reads
\begin{equation}\label{bvsubgraph}
 \Per(\mathcal S_f,V\times\R)
 =|(-Df,dx')|(V)=|V|+\mathcal A(f;V).
\end{equation}
To localize a height function, we use the following consequence of the
$BV$ product rule.
\begin{lemma}\label{cutheight}
Let $V\subset\R^{n-1}$ be open, $f\in BV(V)\cap L^2(V)$, and
$\zeta\in C_c^\infty(V)$ with $0\le\zeta\le1$.
After extending $\zeta f$ by zero outside $V$, we have
\begin{equation*}
 \mathcal A(\zeta f;\R^{n-1})
 \le2\mathcal A(f;V)+\int_V|f|^2|\nabla\zeta|^2\,dx'.
\end{equation*}
\end{lemma}
\begin{proof}
For $F(q)=\sqrt{1+|q|^2}-1$,
$F(\zeta\xi+\omega)\le2F(\xi)+|\omega|^2$ when $0\le\zeta\le1$.
By substituting
$D(\zeta f)=\zeta Df+f\nabla\zeta\,dx'$ into \eqref{bvarea}
and applying the above bound, we obtain the desired inequality,
which completes the proof.
\end{proof}

The Lipschitz approximation is obtained by restricting the height to
points where the maximal function of its derivative is small.
For a locally finite nonnegative Radon measure $\mu$ on $\R^{n-1}$,
its Hardy--Littlewood maximal function is
\[
 \mathcal M\mu(x'):=\sup_{\rho>0}
       \frac{\mu(B'_\rho(x'))}{|B'_\rho|}.
\]

For a locally integrable function $g$, we write $\mathcal Mg:=\mathcal M(|g|\,dx')$,
and the standard weak $L^1$ and strong $L^2$ estimates
\cite{ref33} give

\begin{equation}\label{bvmaximal}
 |\{\mathcal M\mu>\lambda\}|\le C\lambda^{-1}\mu(\R^{n-1}),
 \qquad \|\mathcal Mg\|_2\le C\|g\|_2
\end{equation}
for $\lambda>0$ and $g\in L^2(\R^{n-1})$. 
To obtain the Lipschitz approximation, we use the following
pointwise estimate

\begin{equation}\label{bvpoint}
 |f(x')-f(y')|\le C|x'-y'|
       \bigl(\mathcal M|Df|(x')+\mathcal M|Df|(y')\bigr)
\end{equation}
for $f\in BV(\R^{n-1})$ and Lebesgue points $x',y'$ of $f$,
see \cite{ref3,ref21}.
The restriction of $f$ to its Lebesgue points in
$\{\mathcal M|Df|\le\lambda\}$ therefore admits a $C\lambda$-Lipschitz
extension to $\R^{n-1}$.

We also use the translation estimate for $f\in BV(\R^m)$,
\begin{equation}\label{bvtrans}
 \int_{\R^m}|f(x+\xi)-f(x)|\,dx
 \le|\xi|\,|Df|(\R^m)
\end{equation}
for every $\xi\in\R^m$.
If $U\subset\R^m$ is a bounded Lipschitz domain and
$f\in BV(U)$, its zero extension $\widetilde f$ satisfies
\begin{equation}\label{bvzero}
 |D\widetilde f|(\R^m)
 =|Df|(U)+\int_{\partial U}|\operatorname{Tr}f|\,d\HH^{m-1},
\end{equation}
where $\operatorname{Tr}f$ is the interior trace of $f$ on $\partial U$.

To estimate the fractional perimeter error, we use the following
interpolation inequality in terms of volume and classical perimeter.

\begin{lemma}[{\cite{ref37}}]\label{interp}
If $A\subset\R^n$ has finite measure and finite classical perimeter, then
\[
 P_{2s}(A,\R^n)\le C_{n,s}|A|^{1-2s}\Per(A)^{2s}.
\]
\end{lemma}

\subsection{Uniform flatness and perimeter bounds.}\label{denspre}
Under \eqref{e014}, we establish uniform flatness and local
upper and lower bounds for the classical perimeter of $E$.
The first step is the following lemma on uniform density convergence
and approximation by half-spaces on compact subsets.

\begin{lemma}\label{unifflat}
Let $E$ be stationary in $\Omega$, have locally finite fractional
perimeter, and satisfy \eqref{e014}. For every $K\Subset\Omega$,
the following hold.
\begin{enumerate}
\item[{(i)}] The density excess converges uniformly to zero,
\[
 \eta_K(r):=\sup_{q\in\partial E\cap K}[\Th_E(q,r)-1]
 \longrightarrow0
\]
as $r\downarrow0$.
\item[{(ii)}] For every $\delta>0$, there exists $r_0>0$ such that,
for $p\in\partial E\cap K$ and $0<r<r_0$, there is a half-space $H$
with $p\in\partial H$ such that
\[
 \sup_{y\in\partial E\cap D_r(p)}\dist(y,\partial H)
 +\sup_{y\in\partial H\cap D_r(p)}\dist(y,\partial E)\le\delta r,
\]
and
\[
 \chi_E=\chi_H\quad
 \text{a.e. in }D_r(p)\cap\{x:\dist(x,\partial H)>\delta r\}.
\]
\end{enumerate}
\end{lemma}
\begin{proof}
\textit{(i)} For each small $r>0$, the function
$q\mapsto\Th_E(q,r)$ is continuous on $\partial E\cap K$.
By monotonicity and \eqref{e014}, $\Th_E(q,r)-1$ decreases
pointwise to zero as $r\downarrow0$,
so Dini's theorem gives uniform convergence on $\partial E\cap K$.

\medskip
\noindent\textit{(ii)} Suppose that (ii) fails for some $\delta>0$
along $q_j\in\partial E\cap K$ and $r_j\downarrow0$.
Setting $E_j=(E-q_j)/r_j$, we obtain from (i) and scaling
\[
 \Th_{E_j}(0,R)=\Th_E(q_j,Rr_j)\longrightarrow1
\]
for every $R>0$. By Proposition~\ref{extcompact} and
Corollary~\ref{bdyconv}, after passing to a subsequence we obtain a
stationary set $F$ such that
\[
 \chi_{E_j}\longrightarrow\chi_F
\]
in $L^1_{\loc}(\R^n)$. Moreover, $v_{E_j}^e\to v_F^e$ strongly in
$H^1(B_R^+,z^a\,d\bx)$ for every $R>0$, and the boundaries converge
locally in Hausdorff distance. Using this strong convergence and
the monotonicity formula \eqref{e023}, we obtain
\[
 \Theta_F(0,R)=\theta_{n,s}
\]
for every $R>0$, and
\[
 \bx\cdot\nabla v_F^e=0
\]
almost everywhere in $\R^{n+1}_+$. Thus $F$ is a stationary cone,
which is nontrivial since $0\in\partial F$.
Proposition~\ref{tancones}(ii) then gives $F=H$ for a half-space
$H=\{x\cdot\nu<0\}$, so boundary convergence on $D_2$ yields
\[
 \sup_{y\in\partial E_j\cap D_1}\dist(y,\partial H)
 +\sup_{y\in\partial H\cap D_1}\dist(y,\partial E_j)
 \longrightarrow0.
\]
For large $j$, each of the connected sets
$D_1\cap\{\pm x\cdot\nu>\delta\}$ is disjoint from $\partial E_j$,
so $\chi_{E_j}$ is constant on each set. The $L^1$ convergence to
$\chi_H$ determines these constants and gives
\[
 \chi_{E_j}=\chi_H
\]
almost everywhere in $D_1\cap\{|x\cdot\nu|>\delta\}$.
Rescaling therefore contradicts the choice of $(q_j,r_j)$ and proves (ii).
\end{proof}

We next show that $E$ has locally finite classical perimeter.
This lemma identifies its perimeter measure with surface measure
and gives upper and lower bounds on small boundary balls.
These bounds will be used in the $L^2$-approximation and slicing
arguments. The proof uses the rectifiability and measure estimate
\cite{ref34} together with the half-space limits.

\begin{lemma}\label{measure}
Let $E$ be stationary in $\Omega$, have locally finite fractional
perimeter, and satisfy \eqref{e014}. Then the following hold.
\begin{enumerate}
\item[{(i)}] $E$ has locally finite classical perimeter, so
$\chi_E\in BV_{\loc}(\Omega)$, and
\[
 \mu=|D\chi_E|=\HH^{n-1}\llcorner\partial E\quad\text{in }\Omega.
\]
\item[{(ii)}] For every $K\Subset\Omega$, there exist $c,C,r_0>0$ such that,
for all $q\in\partial E\cap K$ and $0<r<r_0$,
\begin{equation}\label{e029}
 cr^{n-1}\le\mu(D_r(q))\le Cr^{n-1}.
\end{equation}
\end{enumerate}
\end{lemma}
\begin{proof}
\textit{(i)} Fix $K\Subset\Omega$. We choose
$\zeta\in C_c^\infty(B_{4r}(q))$ with $\zeta=1$ on $B_{3r}(q)$
and $|\nabla\zeta|\le C/r$.
Since $|v_E^e|\le1$ and $a=1-2s$, the cutoff term satisfies
\[
 \int_{B_{4r}^+(q)}z^a|v_E^e|^2|\nabla\zeta|^2\,d\bx
 \le \frac{C}{r^2}\int_{B_{4r}^+(q)}z^a\,d\bx
 \le Cr^{n-2s},
\]
while the exterior interactions are bounded by
\[
 \int_{D_{2r}(q)}\int_{\R^n\setminus D_{3r}(q)}
 \frac{dy\,dx}{|x-y|^{n+2s}}
 \le C r^n\int_r^\infty\rho^{-1-2s}\,d\rho
 \le Cr^{n-2s}.
\]
Thus, applying the weighted trace inequality \eqref{exttrace} to
$\zeta v_E^e$ and using Lemma~\ref{unifflat}(i), we obtain
\[
 \begin{aligned}
 r^{2s-n}P_{2s}(E,D_{2r}(q))
 &\le Cr^{2s-n}\int_{B_{4r}^+(q)}
 z^a|\nabla(\zeta v_E^e)|^2\,d\bx+C\\
 &\le Cr^{2s-n}\int_{B_{4r}^+(q)}
 z^a|\nabla v_E^e|^2\,d\bx+C\\
 &\le C\bigl(\Th_E(q,4r)+1\bigr)\le C
 \end{aligned}
\]
uniformly for $q\in\partial E\cap K$ and small $r>0$.
This uniform bound makes the constant in the following area estimate
independent of $q$ and $r$.
Therefore, applying the boundary measure estimate of Wang, Wei and Wu
\cite{ref34} to $(E-q)/r$ and scaling back, we obtain
\begin{equation}\label{boundaryareaupper}
 \HH^{n-1}(\partial E\cap D_r(q))\le Cr^{n-1}.
\end{equation}
Consequently, Federer's finite-perimeter criterion
\cite[Section~3.5]{ref1} gives $\chi_E\in BV_{\loc}(\Omega)$.
To identify its perimeter measure on $\partial E$, we use the half-space
limits in Lemma~\ref{unifflat}, which imply volume density $1/2$
at every point of $\partial E\cap\Omega$.
These points therefore belong to the measure-theoretic boundary, so
Federer's structure theorem \cite[Theorem~3.61]{ref1} gives
\[
 \HH^{n-1}((\partial E\setminus\partial^*E)\cap\Omega)=0.
\]
Together with \eqref{bvstruct}, this yields
\[
 \mu=\HH^{n-1}\llcorner\partial E\quad\text{in }\Omega.
\]

\medskip
\noindent\textit{(ii)} By (i), \eqref{boundaryareaupper} is also an upper
bound for $\mu(D_r(q))$.
For the lower bound, the phase separation in Lemma~\ref{unifflat}(ii)
gives $\min\{|E\cap D_r(q)|,|E^c\cap D_r(q)|\}\ge cr^n$,
so the relative isoperimetric inequality \eqref{bvisoper} yields
\[
 \mu(D_r(q))\ge
 c\min\{|E\cap D_r(q)|,|E^c\cap D_r(q)|\}^{(n-1)/n}
 \ge cr^{n-1}.
\]
Combining this lower bound with \eqref{boundaryareaupper} and (i),
we obtain \eqref{e029}.
\end{proof}

\section{Height and tilt estimates via the Reifenberg method}\label{heights}\label{geomest}
In this section, we use the $L^2$-approximation and Reifenberg method
of Naber and Valtorta \cite{ref28} to establish height and tilt estimates
for $\partial E$ in terms of the density excess at a larger scale.

\begin{theorem}\label{heighttilt}
Let $E$ be stationary in $\Omega$, have locally finite fractional perimeter,
and satisfy \eqref{e014}. There exist $A>1$ and $C<\infty$ such that,
for every $K\Subset\Omega$, there is $r_K>0$ with the following property.
If $p\in\partial E\cap K$ and $0<r<r_K$, then $D_{2Ar}(p)\Subset\Omega$
and there is $\nu\in\mathbb S^{n-1}$ such that
\begin{equation}\label{e036}
 \begin{aligned}
 r^{1-n}\int_{\partial E\cap D_r(p)}(1-\nu_E\cdot\nu)\,d\mu
 +r^{-2}\sup_{y\in\partial E\cap D_r(p)}|(y-p)\cdot\nu|^2\\
 \le C\sup_{q\in\partial E\cap D_{Ar}(p)}[\Th_E(q,Ar)-1],
 \end{aligned}
\end{equation}
where $\mu=|D\chi_E|$ and $\nu_E$ is the exterior unit normal vector.
\end{theorem}

We next introduce Jones' $\beta$-number, which measures how closely
$\partial E$ can be approximated by an affine $(n-1)$-plane in $L^2(\mu)$.
Following Naber and Valtorta
\cite{ref28}, set
\[
 \beta_{\mu,2}^{n-1}(q,r)^2=r^{-n-1}\inf_L
       \int_{D_r(q)}\dist(y,L)^2\,d\mu(y),
\]
where the infimum is over affine $(n-1)$-planes in $\R^n$.
The next lemma bounds $\beta_{\mu,2}^{n-1}(q,r)^2$ by the integral of
$\Th_E(y,8r)-\Th_E(y,r)$ with respect to $d\mu(y)$ on $D_r(q)$.
To prove this estimate, we follow the $L^2$-approximation approach of
Naber and Valtorta \cite{ref28}, and related weighted estimates
are given in \cite{refhxz,ref34,refwxz}.
In contrast, we choose an auxiliary plane directly without an eigenvalue decomposition. This is possible
because the extension is scalar and the approximating planes have codimension one.

\begin{lemma}\label{betabound}
Under the assumptions of Theorem~\ref{heighttilt}, for every
$K\Subset\Omega$ there exists $r_K>0$ such that, for
$q\in\partial E\cap K$ and $0<r<r_K$,
\begin{equation}\label{e031}
 \beta_{\mu,2}^{n-1}(q,r)^2\le Cr^{1-n}\int_{D_r(q)}
 [\Th_E(y,8r)-\Th_E(y,r)]\,d\mu(y).
\end{equation}
\end{lemma}
\begin{proof}
We rescale to $q=0$ and $r=1$.
For a fixed $\bx=(x,z)$ with $\nabla_xv_E^e(\bx)\ne0$, let
\[
 L_{\bx}=\{y\in\R^n:y\cdot\nabla_xv_E^e(\bx)=\bx\cdot\nabla v_E^e(\bx)\}.
\]
Since
\[
 \dist(y,L_{\bx})
 =\frac{|(x-y,z)\cdot\nabla v_E^e(\bx)|}{|\nabla_xv_E^e(\bx)|},
\]
the definition of $\beta_{\mu,2}^{n-1}(0,1)$ gives
\[
 \beta_{\mu,2}^{n-1}(0,1)^2|\nabla_xv_E^e(\bx)|^2
 \le\int_{D_1}|(x-y,z)\cdot\nabla v_E^e(\bx)|^2\,d\mu(y).
\]
This inequality also holds when $\nabla_xv_E^e(\bx)=0$,
so we may integrate over $B_4^+\setminus\overline{B_3^+}$ with weight $z^a$.
Since $1<|\bx-(y,0)|<8$ for $\bx\in B_4^+\setminus\overline{B_3^+}$ and $y\in D_1$,
Tonelli's theorem and the monotonicity formula~\eqref{e023} give
\begin{equation}\label{e032}
 \begin{aligned}
 &\beta_{\mu,2}^{n-1}(0,1)^2
       \int_{B_4^+\setminus\overline{B_3^+}}z^a|\nabla_xv_E^e|^2\,d\bx\\
 &\qquad \le \int_{D_1}\int_{B_4^+\setminus\overline{B_3^+}}
 z^a|(x-y,z)\cdot\nabla v_E^e|^2\,d\bx\,d\mu(y)\\
 &\qquad \le C\int_{D_1}\int_{B_8^+(y)\setminus B_1^+(y)}
 \frac{z^a|(x-y,z)\cdot\nabla v_E^e|^2}{|(x-y,z)|^{n+2-2s}}
 \,d\bx\,d\mu(y)\\
 &\qquad\le C\int_{D_1}
       [\Th_E(y,8)-\Th_E(y,1)]\,d\mu(y).
 \end{aligned}
\end{equation}
For any $q_j\in\partial E\cap K$ and $r_j\downarrow0$, set
$E_j=(E-q_j)/r_j$. Lemma~\ref{unifflat} and
Proposition~\ref{extcompact} give, along a subsequence,
\[
 v_{E_j}^e\to v_H^e\quad\text{strongly in }H^1(B_4^+,z^a\,d\bx)
\]
and
\[
 \int_{B_4^+\setminus\overline{B_3^+}}z^a|\nabla_xv_{E_j}^e|^2\,d\bx\to c_{n,s}>0,
\]
where $H$ is a half-space through the origin. Rotation invariance
makes $c_{n,s}$ independent of $H$.
Thus, scaling back gives
\[
 \int_{B_{4r}^+(q)\setminus\overline{B_{3r}^+(q)}}
 z^a|\nabla_xv_E^e|^2\,d\bx
 \ge \frac{c_{n,s}}{2}\,r^{n-2s}
\]
for all $q\in\partial E\cap K$ and $0<r<r_K$.
Using this lower bound in the rescaled form of \eqref{e032}, we obtain
\[
 \beta_{\mu,2}^{n-1}(q,r)^2
 \le Cr^{1-n}\int_{D_r(q)}
 [\Th_E(y,8r)-\Th_E(y,r)]\,d\mu(y),
\]
which proves \eqref{e031}.
\end{proof}

The next lemma bounds the integral of the squares of Jones'
$\beta$-numbers by the density excess on a larger ball.
The proof integrates \eqref{e031} over centers and radii, as in
\cite{ref28,refhxz}.

\begin{lemma}\label{betasum}
Let $E$ satisfy the assumptions of Theorem~\ref{heighttilt}, and let
$K\Subset K_1\Subset\Omega$. Then there exist $C,r_0>0$ such that
\begin{equation}\label{e034}
 r^{1-n}\int_{\partial E\cap D_r(p)}\int_0^r
 \beta_{\mu,2}^{n-1}(q,t)^2\,\frac{dt}{t}\,d\mu(q)\le C\eta_{K_1}(8r)
\end{equation}
for every $p\in\partial E\cap K$ and $0<r<r_0$.
\end{lemma}
\begin{proof}
We set $W_t(y)=\Th_E(y,8t)-\Th_E(y,t)$. Since
$\Th_E(y,t)\to1$ as $t\downarrow0$, for $y\in\partial E\cap K_1$,
\[
 \int_0^r W_t(y)\,\frac{dt}{t}
 =\int_r^{8r}[\Th_E(y,t)-1]\,\frac{dt}{t}
 \le (\log8)\eta_{K_1}(8r).
\]
For $r$ small enough that $D_{2r}(p)\subset K_1$,
we integrate \eqref{e031} and apply Tonelli's theorem to obtain
\[
 \begin{aligned}
 &\int_{D_r(p)}\int_0^r\beta_{\mu,2}^{n-1}(q,t)^2
       \,\frac{dt}{t}\,d\mu(q)\\
 &\quad\le C\int_{D_{2r}(p)}\int_0^r
       t^{1-n}\mu(D_t(y))W_t(y)\,\frac{dt}{t}\,d\mu(y)\\
 &\quad\le C\mu(D_{2r}(p))\eta_{K_1}(8r)
       \le Cr^{n-1}\eta_{K_1}(8r),
 \end{aligned}
\]
where we used the upper mass bound \eqref{e029} in the last line,
which proves \eqref{e034}.
\end{proof}

\par\medskip
We now combine Lemmas~\ref{unifflat}, \ref{measure}, \ref{betabound}
and~\ref{betasum} with the Reifenberg construction to prove
Theorem~\ref{heighttilt}.

\begin{proof}[Proof of Theorem~\ref{heighttilt}]
By translation and scaling, we may assume that $p=0$ and $r=1$.
We fix a sufficiently large $R_*>8$, choose $A\ge16R_*$, and set
\[
 \eta=\sup_{q\in\partial E\cap D_A}[\Th_E(q,A)-1].
\]
For $q\in\partial E\cap D_{R_*}$ and $0<t\le R_*$,
Lemmas~\ref{measure}, \ref{betabound} and~\ref{betasum} give
\begin{equation}\label{geomdata}
 ct^{n-1}\le\mu(D_t(q))\le Ct^{n-1},
\end{equation}
together with the approximation bounds
\begin{equation}\label{geomapprox}
 \beta_{\mu,2}^{n-1}(q,t)^2\le C\eta
\end{equation}
and
\begin{equation}\label{geomint}
 \int_{\partial E\cap D_t(q)}\int_0^t
 \beta_{\mu,2}^{n-1}(y,\rho)^2\,\frac{d\rho}{\rho}\,d\mu(y)
 \le C\eta t^{n-1}.
\end{equation}
By Lemma~\ref{measure}, $\mu=\HH^{n-1}\llcorner\partial E$, so
estimate~\eqref{geomint} gives the integral bound in the $W^{1,p}$-Reifenberg theorem
with $k=n-1$ \cite[Theorem~3.2]{ref28}.
We then fix a small $\delta>0$ and, by Lemma~\ref{unifflat}, take $r_K$
small enough that both this bound and the flatness at every smaller scale
satisfy the assumptions of the theorem.

We divide the proof into three steps.

\medskip
\noindent\textbf{Step 1. Area estimates.}
We first compare the approximating planes. Let $L_j$ be an $L^2$ best approximating plane for $\mu$ in
$D_{t_j}(q_j)$, and let
$\pi_j$ be its orthogonal projection. If $ct\le t_j\le Ct$ and
$D_{ct}(a)\subset D_{t_1}(q_1)\cap D_{t_2}(q_2)$ for some
$a\in\partial E$, the mass bounds in \eqref{geomdata} allow us to apply
\cite[Lemma~4.8]{ref28} and obtain
\begin{equation}\label{planecmp}
 \|D\pi_1-D\pi_2\|
 +t^{-1}\sup_{D_{ct}(a)}|\pi_1-\pi_2|
 \le C\bigl(\beta_{\mu,2}^{n-1}(q_1,t_1)+\beta_{\mu,2}^{n-1}(q_2,t_2)\bigr).
\end{equation}
Here $D\pi_j$ is the projection onto the linear space parallel to
$L_j$, and $C$ may depend on the fixed ratios of the radii.

To construct the approximating surfaces, we choose a best plane $L_*$ on
$D_8$ and set $r_i=\rho^i$, where $0<\rho<1/2$ is fixed and small. Starting from $L_*$, we apply the smooth projection construction to $\partial E$
\cite[Definition~4.10 and Sections~5.5,~6.1]{ref28}.
At scale $r_{i+1}$, let $\pi_{i+1,k}$ be the projections onto the
local best planes and let $\lambda_{i+1,k}$ be the smooth cutoffs
in this construction. The corresponding projection maps are given by
\[
 \sigma_{i+1}(x)
 =x+\sum_k\lambda_{i+1,k}(x)(\pi_{i+1,k}(x)-x),
\]
and we define the surfaces by $T_0=L_*$ and
\[
 T_{i+1}=\sigma_{i+1}(T_i).
\]
We use a fixed cylinder $D_2\Subset Q\Subset D_{R_*}$ and take
the cutoffs to vanish near $\partial Q$, so that
$\sigma_i=\operatorname{id}$ and $T_i=L_*$ there.
The resulting surfaces $T_i$ are smooth and embedded, and the maps
$\sigma_{i+1}|_{T_i}:T_i\to T_{i+1}$ are diffeomorphisms satisfying
\[
 \sup_{x\in T_i}|\sigma_{i+1}(x)-x|\le C\delta r_i.
\]
Moreover, $T_i$ converges to $\partial E$ locally in Hausdorff distance in $D_2$.

To estimate their areas, we apply \cite[equations~(5.56)--(5.63)]{ref28}
with $k=n-1$ and $d\mu=d\HH^{n-1}|_{\partial E}$ to obtain
\begin{equation}\label{e039}
 \HH^{n-1}(T_{i+1}\cap Q)-\HH^{n-1}(T_i\cap Q)
 \le C\int_{\partial E\cap D_{R_*}}
                  \beta_{\mu,2}^{n-1}(y,\Lambda r_i)^2\,d\mu(y),
\end{equation}
where $\Lambda>1$ is a fixed constant depending on $n$ and $\rho$.
To sum this estimate over the scales, we take $R_*$ large enough to contain
the balls used in the construction and to satisfy $R_*\ge2\Lambda$.
For $\Lambda r_i\le t\le2\Lambda r_i$, we have
$\beta_{\mu,2}^{n-1}(y,\Lambda r_i)^2\le2^{n+1}\beta_{\mu,2}^{n-1}(y,t)^2$, so
\[
 \beta_{\mu,2}^{n-1}(y,\Lambda r_i)^2
 \le C\int_{\Lambda r_i}^{2\Lambda r_i}\beta_{\mu,2}^{n-1}(y,t)^2\,\frac{dt}{t}.
\]
Since the intervals $(\Lambda r_i,2\Lambda r_i)$ are disjoint and lie in
$(0,R_*)$, summing \eqref{e039} and using \eqref{geomint} gives
\begin{equation}\label{e040}
 \begin{aligned}
 &\HH^{n-1}(T_i\cap Q)-\HH^{n-1}(L_*\cap Q)\\
 &\le C\sum_{j<i}\int_{\partial E\cap D_{R_*}}
                       \beta_{\mu,2}^{n-1}(y,\Lambda r_j)^2\,d\mu(y)\\
 &\le C\int_{\partial E\cap D_{R_*}}\int_0^{R_*}
                       \beta_{\mu,2}^{n-1}(y,t)^2\,\frac{dt}{t}\,d\mu(y)
 \le C\eta.
 \end{aligned}
\end{equation}

\medskip
\noindent\textbf{Step 2. Tilt estimates.}
We express $L_*$ and its lower half-space as
\[
 L_* =\{x:x\cdot\nu=c_*\},\qquad H_* =\{x:x\cdot\nu<c_*\}.
\]
By Lemma~\ref{unifflat}, we choose the sign of $\nu$ so that, for
a fixed small $\delta_0>0$,
\[
 \chi_E=\chi_{H_*}\quad\text{a.e. in }
 Q\cap\{|x\cdot\nu-c_*|>\delta_0\}.
\]
By taking $\delta$ smaller, the displacement estimate in Step~1 ensures
$T_i\cap Q\subset\{|x\cdot\nu-c_*|<\delta_0\}$.
Let $F_i$ be the side of $T_i$ containing the lower face of $Q$, so that
$\partial F_i\cap Q=T_i\cap Q$. Since $F_i=H_*$ near $\partial Q$ and
$T_i$ lies in the slab, for almost every $x\in Q$ with
$|x\cdot\nu-c_*|>\delta_0$ we have
\[
 \chi_{F_i}(x)=\chi_{H_*}(x).
\]
The difference $\chi_{F_i}-\chi_{H_*}$ has compact support in $Q$, so
\[
 \int_Q\nu\cdot D(\chi_{F_i}-\chi_{H_*})=0.
\]
With $\nu_i$ and $\nu$ denoting the exterior unit normal vectors of
$F_i$ and $H_*$, respectively, the Gauss--Green formula applied to this
identity gives
\[
 \begin{aligned}
 \int_{T_i\cap Q}\nu_i\cdot\nu\,d\HH^{n-1}
 &=-\int_Q\nu\cdot D\chi_{F_i}
 =-\int_Q\nu\cdot D\chi_{H_*}\\
 &=\int_{L_*\cap Q}\nu\cdot\nu\,d\HH^{n-1}
 =\HH^{n-1}(L_*\cap Q).
 \end{aligned}
\]
Combining this identity with \eqref{e040}, we obtain
\[
 \frac12\int_{T_i\cap Q}|\nu_i-\nu|^2\,d\HH^{n-1}
 =\HH^{n-1}(T_i\cap Q)-\HH^{n-1}(L_*\cap Q)
 \le C\eta.
\]

To pass the tilt estimate to $E$, we identify the limit of $F_i$.
The local Reifenberg theorem
\cite[Theorem~2.18 and Remark~2.7]{ref28} provides an open set
$D_1\Subset D\Subset D_2$ with
\[
 D\setminus\partial E=D_-\cup D_+,\qquad
 \chi_E=1\ \text{on }D_-,\quad \chi_E=0\ \text{on }D_+.
\]
The sets $D_\pm$ are connected and meet the regions
$\{\pm(x\cdot\nu-c_*)>\delta_0\}$.
By the area bound and $BV$ compactness, we may pass to a subsequence such that
$\chi_{F_i}\to\chi_F$ in $L^1_{\loc}(D)$.
For every $U\Subset D_\pm$, Hausdorff convergence gives
$T_i\cap U=\varnothing$ for all large $i$, so lower semicontinuity yields
\[
 |D\chi_F|(U)\le\liminf_i|D\chi_{F_i}|(U)=0.
\]
Since $D_-$ and $D_+$ are connected, $\chi_F$ is constant almost
everywhere on each of them, and the values of $\chi_{F_i}$ in the lower
and upper regions determine these constants. Thus
\[
 \chi_F=
 \begin{cases}
  1 & \text{a.e. in }D_-,\\
  0 & \text{a.e. in }D_+.
 \end{cases}
\]
Together with $|\partial E\cap D|=0$, this shows that $\chi_F=\chi_E$
almost everywhere in $D$, and hence
\[
 \chi_{F_i}\to\chi_E\ \text{in }L^1_{\loc}(D),\qquad
 D\chi_{F_i}\stackrel{*}{\rightharpoonup}D\chi_E\ \text{in }D.
\]
For $\varphi\in C_c^1(D_1)$ with $0\le\varphi\le1$, lower
semicontinuity of total variation then gives
\[
 \begin{aligned}
 \int\varphi(1-\nu_E\cdot\nu)\,d\mu
 &=\int\varphi\,d|D\chi_E|+\int\varphi\nu\cdot D\chi_E\\
 &\le\liminf_i\left(\int\varphi\,d|D\chi_{F_i}|
                  +\int\varphi\nu\cdot D\chi_{F_i}\right)\\
 &=\liminf_i\int_{T_i}\varphi(1-\nu_i\cdot\nu)\,d\HH^{n-1}
 \le C\eta.
 \end{aligned}
\]
Letting $\varphi\uparrow1$ on $D_1$, we conclude that
\[
 \int_{\partial E\cap D_1}(1-\nu_E\cdot\nu)\,d\mu\le C\eta.
\]

\medskip
\noindent\textbf{Step 3. Height estimates.}
For $y\in\partial E\cap D_1$, we put $t_j=2^{-j}$ and choose a best
plane $L_j$ on $D_{t_j}(y)$. Denoting its orthogonal projection by
$\pi_j$, we set $d_j=|y-\pi_j(y)|$.
A best plane contains the center of mass, so
\[
 a_j=\frac1{\mu(D_{t_j}(y))}\int_{D_{t_j}(y)}x\,d\mu(x)\in L_j,
\]
and hence $d_j\le|y-a_j|\le t_j$.
By \eqref{planecmp} and \eqref{geomapprox},
\[
 \begin{aligned}
 d_j&\le d_{j+1}+|\pi_j(y)-\pi_{j+1}(y)|\\
 &\le d_{j+1}+Ct_j\bigl(\beta_{\mu,2}^{n-1}(y,t_j)+\beta_{\mu,2}^{n-1}(y,t_{j+1})\bigr)
 \le d_{j+1}+Ct_j\sqrt\eta.
 \end{aligned}
\]
The same comparison between $L_0$ and $L_*$ gives
$\dist(y,L_*)\le d_0+C\sqrt\eta$, so summing the preceding inequalities
yields, for every $m\ge1$,
\[
 \dist(y,L_*)\le d_m+C\sqrt\eta\sum_{j=0}^{m}2^{-j}
 \le2^{-m}+C\sqrt\eta.
\]
Letting $m\to\infty$ and using $0\in\partial E$, we obtain
\[
 |c_*|=\dist(0,L_*)\le C\sqrt\eta,
\]
and therefore
\[
 \sup_{y\in\partial E\cap D_1}|y\cdot\nu|
 \le\sup_{y\in\partial E\cap D_1}|y\cdot\nu-c_*|+|c_*|
 \le C\sqrt\eta.
\]
Combining this with Step~2 and scaling back, we obtain \eqref{e036}.
\end{proof}

\section{Lipschitz approximation and the weak height equation}\label{graphsec}
In this section, we construct a Lipschitz approximation of
$\partial E$ and derive a weak equation for the height.
The main results are Propositions~\ref{graphrepl} and~\ref{heighteq}.

\subsection{Slicing and Lipschitz approximation.}\label{slicegraph}
In this subsection, we construct a Lipschitz approximation locally in a cylinder
assuming the bounds on height and tilt given below.
Let $C_R=B'_R\times(-R,R)$ be a fixed cylinder and let $0<h<R/8$.
We assume that $E$ has finite classical perimeter in $C_R$ and that,
up to a set of measure zero,
\[
 B'_R\times(-R,-h)\subset E\cap C_R\subset B'_R\times(-R,h).
\]
Thus, on almost every vertical slice, $\chi_E=1$ below $-h$ and
$\chi_E=0$ above $h$. We also measure the tilt by
\[
 e:=\int_{\partial^*E\cap C_R}(1-\nu_E\cdot e_n)\,d\HH^{n-1}
   =\frac12\int_{\partial^*E\cap C_R}|\nu_E-e_n|^2\,d\HH^{n-1},
\]
where $R^{1-n}e$ is the cylindrical excess
\cite{ref25}. For the approximation below, we take $\eta>0$
sufficiently small, depending on the fixed cylinders and $C_0$.

\begingroup

The next proposition constructs a set $G$ that agrees with $E$ outside
$C_R$ and is the subgraph of a Lipschitz function in a smaller cylinder.
It also estimates the volume and fractional perimeter of $E\triangle G$.

\begin{proposition}\label{graphrepl}
Let $C_r\Subset C_R$ be fixed cylinders. Suppose that the preceding
assumptions hold in $C_R$, with $h\le C_0\eta$ and $e\le C_0\eta^2$.
We set $\kappa=(1-2s)/4$ and $\gamma=(1-2s)/2$.
Then there exist a Lipschitz function $w$ of fixed compact support and
a set $G\subset\R^n$ with the following properties.
\begin{enumerate}
\item[{(i)}] $\displaystyle
 G\cap C_r=\mathcal S_w\cap C_r,\qquad
 G\setminus C_R=E\setminus C_R$.
\item[{(ii)}] $\displaystyle
 \|w\|_\infty+\|w\|_{H^1}\le C\eta,\qquad
 \Lip(w)\le C\eta^\kappa$.
\item[{(iii)}] $\displaystyle
 |E\triangle G|\le C\eta^{3-2\kappa},\qquad
 P_{2s}(E\triangle G,\R^n)\le C\eta^{2+\gamma}$.
\end{enumerate}
The constant $C$ depends on the fixed cylinders.
\end{proposition}
\endgroup

After scaling to $R=2$, we define the height $u$
from the vertical slices of $E$.
For almost every $x'\in B'_2$, the set
\[
 E_{x'}\cap(-2,2)=\{r\in(-2,2):(x',r)\in E\}
\]
is a finite union of intervals up to a set of measure zero. Let $r_1(x')<\cdots<r_{N(x')}(x')$ denote the jump points
of $\chi_{E_{x'}}$ in $(-2,2)$, where $N(x')$ is odd because the two ends
of the slice lie in opposite phases.
We define $\epsilon_i(x')=(-1)^{i+1}$, with $+1$ for a change
from $1$ to $0$. The height is then given by
\[
 u(x'):=\int_{-2}^{2}(\chi_E(x',r)-\chi_H(r))\,dr
       =\sum_{i=1}^{N(x')}\epsilon_i(x')r_i(x'),
\]
and we set
\[
 b(x'):=N(x')-1,
\]
which counts the additional phase changes.

The identity $|E_{x'}\cap(-2,2)|=2+u(x')$ shows that
$(-2,u(x'))$ has the same length as the original slice.
We extend $u$ by zero outside $B'_2$ and define the auxiliary set
\[
 A:=(E\cap C_2)\cup(H\setminus C_2).
\]
We then replace each vertical slice of $A$ by $(-\infty,u(x'))$ to obtain
its vertical rearrangement $\mathcal S_u=\{(x',r):r<u(x')\}$,
see \cite{ref16}.

\begingroup

For almost every $x'$ with $b(x')=0$, we have $N(x')=1$, so, up to a set
of measure zero,
\[
 E_{x'}\cap(-2,2)=(-2,u(x')).
\]
The next lemma bounds $\int b$ and the area excess of $u$ by $e$,
and also estimates the difference between $E$ and $\mathcal S_u$.
To prove these bounds, we use the projection argument in
\cite{refss}.

\begin{lemma}\label{bvheight}
Under the assumptions of Section~\ref{slicegraph}, the following hold.
\begin{enumerate}
\item[{(i)}] $\displaystyle
 \int_{B'_2}b\,dx'\le e,\qquad |\{b>0\}|\le e/2,$\itemeqnum{e043}
\item[{(ii)}] $\displaystyle
 u\in BV(B'_2),\qquad \|u\|_\infty\le h,\qquad
 \mathcal A(u;B'_2)\le e,$\itemeqnum{e044}
\item[{(iii)}] $\displaystyle
 |(E\triangle\mathcal S_u)\cap C_2|\le Che,\qquad
 \Per(E\triangle\mathcal S_u,C_2)\le Ce.$\itemeqnum{e045}
\end{enumerate}
\end{lemma}
\endgroup
\begin{proof}
\textit{(i)} For every measurable $B\subset B'_2$, the slicing formula \eqref{bvslicing}
and the area formula for the projection $\pi(x',r)=x'$ give
\begin{equation}\label{e046}
 \begin{aligned}
 \int_BN(x')\,dx'&=\int_{\partial^*E\cap\pi^{-1}(B)\cap C_2}|\nu_E\cdot e_n|\,d\HH^{n-1},\\
 |B|&=\int_{\partial^*E\cap\pi^{-1}(B)\cap C_2}\nu_E\cdot e_n\,d\HH^{n-1}.
 \end{aligned}
\end{equation}
Subtracting the two identities and using $|\nu_E\cdot e_n|\le1$, we obtain
\[
 \int_{B'_2}(N-1)\,dx'\le\int_{\partial^*E\cap C_2}(1-\nu_E\cdot e_n)\,d\HH^{n-1}=e.
\]
Since $N-1\ge2$ on $\{b>0\}$, this proves \eqref{e043}.

\medskip
\noindent\textit{(ii)} By the phase conditions, we have
\[
 u(x')=\int_{-h}^h\chi_E(x',r)\,dr-h,\qquad |u(x')|\le h.
\]
For $\varphi\in C_c^1(B'_2;\R^{n-1})$, integration by parts gives
\[
 \begin{aligned}
 \int_{B'_2}u\,\operatorname{div}'\varphi\,dx'
 &=\int_{C_2}\chi_E(x',r)\operatorname{div}'\varphi(x')\,dx'\,dr\\
 &=\int_{\Sigma_2}\varphi(x')\cdot\nu'_E\,d\HH^{n-1},
 \end{aligned}
\]
where $\Sigma_2=\partial^*E\cap C_2$ and $\nu_E=(\nu'_E,\nu_{E,n})$.
Since $|\nu'_E|\le1$, the right-hand side is bounded by
$\|\varphi\|_\infty\HH^{n-1}(\Sigma_2)$, so $u\in BV(B'_2)$ and
\[
 -Du=\pi_\#(\nu'_E\HH^{n-1}\llcorner \Sigma_2).
\]
Combining this with the second identity in \eqref{e046}, we obtain
\[
 (-Du,dx')=\pi_\#(\nu_E\HH^{n-1}\llcorner \Sigma_2).
\]
For a Borel set $B\subset B'_2$, the decomposition
$Du=\nabla u\,dx'+D^{\mathrm{sing}}u$ and \eqref{bvarea} give
\[
 \begin{aligned}
 |(-Du,dx')|(B)
 &=\int_B\sqrt{1+|\nabla u|^2}\,dx'+|D^{\mathrm{sing}}u|(B)\\
 &=|B|+\mathcal A(u;B).
 \end{aligned}
\]
On the other hand, \eqref{e046} gives
\[
 \HH^{n-1}(\Sigma_2\cap\pi^{-1}(B))-|B|
 =\int_{\Sigma_2\cap\pi^{-1}(B)}(1-\nu_{E,n})\,d\HH^{n-1}\le e.
\]
Using $|\pi_\#M|\le\pi_\#|M|$ for finite vector measures $M$,
together with $|\nu_E|=1$, we obtain
\begin{equation}\label{e047}
 \begin{aligned}
 |B|+\mathcal A(u;B)&=|(-Du,dx')|(B)\\
 &\le\HH^{n-1}(\Sigma_2\cap\pi^{-1}(B))\le|B|+e.
 \end{aligned}
\end{equation}
Subtracting $|B|$ and taking $B=B'_2$, we obtain
$\mathcal A(u;B'_2)\le e$, which proves \eqref{e044}.

\medskip
\noindent\textit{(iii)} In $C_2$, the sets $E$ and $\mathcal S_u$ agree over $\{b=0\}$,
so their difference lies in $\{b>0\}\times(-h,h)$.
Fubini's theorem and (i) therefore give
\[
 |(E\triangle \mathcal S_u)\cap C_2|\le2h|\{b>0\}|\le he.
\]
To estimate the perimeter, we note that the graph parts of $\partial^*E$
and $\partial^*\mathcal S_u$ coincide and cancel over $\{b=0\}$,
see \cite[Section~2]{refss}.
The area of $\{x\in \Sigma_2:\nu_{E,n}(x)=0\}$ is at most $e$, while for
$\mathcal S_u$ the corresponding area is $|D^{\mathrm{sing}}u|(B'_2)$.
Applying \eqref{e047} with $B=\{b>0\}$ and using (i)--(ii), we obtain
\[
 \begin{aligned}
 \Per(E\triangle\mathcal S_u,C_2)
 &\le\HH^{n-1}(\Sigma_2\cap\pi^{-1}(\{b>0\}))
      +|(-Du,dx')|(\{b>0\})\\
 &\quad+e+|D^{\mathrm{sing}}u|(B'_2)\\
 &\le2|\{b>0\}|+4e\le Ce,
 \end{aligned}
\]
which proves \eqref{e045}.
\end{proof}

To localize $u$, we choose $\zeta\in C_c^\infty(B'_2)$ with
$0\le\zeta\le1$ and extend $\zeta u$ by zero.
Lemmas~\ref{cutheight} and~\ref{bvheight} then give
\[
 \mathcal A(\zeta u;\R^{n-1})
 \le2e+h^2\|\nabla\zeta\|_2^2.
\]

\begingroup

{Following the standard maximal-function approach to $BV$ Lipschitz
truncation, we approximate the height $u$ by a Lipschitz function $w$ that
agrees with $u$ where the maximal function of $|Du|$ is small; see \cite{ref3}.}
The following lemma also bounds $|\{w\ne u\}|$ and
$\Per(\mathcal S_u\triangle\mathcal S_w)$.
\begin{lemma}\label{truncate}
We fix $R,C_0>0$. There exist $L,C>1$ and $R_1>R$, depending only on
$n,R,C_0$, with the following property. Assume that
\begin{gather*}
 u\in BV(\R^{n-1}),\qquad 0<\eta<1,\qquad L\eta\le\lambda<1,\\
 \supp u\subset B'_R,\qquad \|u\|_\infty\le\eta,\qquad
 \mathcal A(u;\R^{n-1})\le C_0\eta^2.
\end{gather*}
Then there is a Lipschitz function $w$, supported in $B'_{R_1}$, such that
\begin{enumerate}
\item[{(i)}] $\displaystyle
 \|w\|_\infty\le\eta,\qquad \Lip(w)\le C\lambda,\qquad
 \|\nabla w\|_2^2\le C\eta^2,$
\item[{(ii)}] $\displaystyle
 |\{w\ne u\}|\le C\eta^2\lambda^{-2},$
\item[{(iii)}] $\displaystyle
 |\mathcal S_u\triangle\mathcal S_w|\le C\eta^3\lambda^{-2},\qquad
 \Per(\mathcal S_u\triangle\mathcal S_w)\le C\eta^2\lambda^{-2}.$\itemeqnum{e050}
\end{enumerate}
\end{lemma}
\endgroup
\begin{proof}
\textit{(i)} We split the absolutely continuous part of $Du$ at
$|\nabla u|=1$ by setting
\[
 g=\nabla u\,\chi_{\{|\nabla u|\le1\}},\qquad
 \mu_1=\nabla u\,\chi_{\{|\nabla u|>1\}}\,dx'+D^{\mathrm{sing}}u.
\]
Then
\[
 Du=g\,dx'+\mu_1,
\]
and the area-excess bound together with \eqref{bvarea} gives
\[
 \|g\|_2^2+|\mu_1|(\R^{n-1})\le C\eta^2.
\]
For $O_\lambda=\{\mathcal M|Du|>\lambda\}$, the maximal-function bounds
\eqref{bvmaximal} then imply
\[
 |O_\lambda|
 \le C\lambda^{-2}\|g\|_2^2+C\lambda^{-1}|\mu_1|(\R^{n-1})
 \le C\eta^2\lambda^{-2}.
\]
By \eqref{bvpoint}, we can now choose a $C\lambda$-Lipschitz extension
$w$ of $u|_{O_\lambda^c}$ with $\|w\|_\infty\le\eta$.
Since $|Du|(\R^{n-1})\le C\eta$, choosing $L$ large ensures
$O_\lambda\subset B'_{R+1}$ and $w=u=0$ outside $B'_{R+1}$.
We may therefore take $R_1=R+2$.

Using locality of the weak derivative and the Lipschitz bound, we also obtain
\[
 \|\nabla w\|_2^2\le\|g\|_2^2+C\lambda^2|O_\lambda|\le C\eta^2.
\]
\medskip
\noindent\textit{(ii)} Since $w=u$ almost everywhere on $O_\lambda^c$,
the bound for $|O_\lambda|$ proves (ii).

\medskip
\noindent\textit{(iii)} For the volume estimate, Fubini's theorem and the bound for $|O_\lambda|$ give
\[
 |\mathcal S_u\triangle \mathcal S_w|=\int|u-w|\,dx'\le2\eta|O_\lambda|
 \le C\eta^3\lambda^{-2}.
\]
For the perimeter estimate, we use the subgraph perimeter formula and the fact
that the graphs agree on $O_\lambda^c$ to obtain
\[
 \Per(\mathcal S_u\triangle\mathcal S_w)
 \le C|O_\lambda|+\mathcal A(u)+\mathcal A(w)
 \le C\eta^2\lambda^{-2},
\]
which proves \eqref{e050}.
\end{proof}

\par\medskip
We now combine the height and Lipschitz truncation estimates with
Lemma~\ref{interp} to prove Proposition~\ref{graphrepl}.

\begin{proof}[Proof of Proposition~\ref{graphrepl}]
\textit{(i)} We choose $r=\rho_0<\rho_1<\rho_2<\rho_3=R$
and a cutoff equal to one on $B'_{\rho_2}$, supported in $B'_{\rho_3}$.
By Lemmas~\ref{cutheight} and~\ref{bvheight}, the cutoff height has
$L^\infty$ norm at most $C\eta$ and area excess at most $C\eta^2$.
Applying Lemma~\ref{truncate} with $\lambda=\eta^\kappa$ then gives a
Lipschitz function $w$.

Combining \eqref{e045} and \eqref{e050}, we obtain
\begin{align*}
 |(E\triangle \mathcal S_w)\cap C_{\rho_2}|&\le C(\eta^3+\eta^3\lambda^{-2})
 \le C\eta^{3-2\kappa},\\
 \Per(E\triangle \mathcal S_w,C_{\rho_2})&\le C(\eta^2+\eta^2\lambda^{-2})
 \le C\eta^{2-2\kappa}.
\end{align*}
The coarea formula then gives a radius $\rho\in(\rho_0,\rho_1)$
at which the traces exist and
\[
 \HH^{n-1}((E\triangle\mathcal S_w)\cap\partial C_\rho)
 \le C\eta^{3-2\kappa}.
\]
With this choice of $\rho$, we set
\[
 G=(\mathcal S_w\cap C_\rho)\cup(E\setminus C_\rho),
\]
so that
\[
 E\triangle G=(E\triangle\mathcal S_w)\cap C_\rho.
\]
Since $r<\rho<R$, this proves (i).

\medskip
\noindent\textit{(ii)} By Lemma~\ref{truncate}, we have
$\|w\|_\infty+\|\nabla w\|_2\le C\eta$ and
$\Lip(w)\le C\eta^\kappa$.
Since the support is fixed, we also have $\|w\|_{H^1}\le C\eta$.

\medskip
\noindent\textit{(iii)} Combining the preceding bounds with the zero-extension
formula \eqref{bvzero}, we obtain
\[
 |E\triangle G|\le C\eta^{3-2\kappa},\qquad
 \Per(E\triangle G)\le C\eta^{2-2\kappa}+C\eta^{3-2\kappa}
 \le C\eta^{2-2\kappa}.
\]
Applying Lemma~\ref{interp} to $E\triangle G$ then gives
\[
 P_{2s}(E\triangle G,\R^n)
 \le C\eta^{3-2s-2\kappa}=C\eta^{2+\gamma},
\]
which proves (iii).
\end{proof}

\subsection{The weak height equation.}\label{weakheight}
We derive the height equation from vertical variations.
We first recall that, for a set $F$ of locally finite fractional perimeter
in $\Omega$ and $V\in C_c^1(\Omega;\R^n)$, the first variation is
\begin{equation}\label{firstvar}
 \begin{aligned}
 \delta P_{2s}(F)[V]
 &=\iint_{F\times F^c}\biggl[\operatorname{div}V(x)+\operatorname{div}V(y)\\
 &\hspace{4em}-(n+2s)\frac{(x-y)\cdot(V(x)-V(y))}{|x-y|^2}\biggr]
       \frac{dx\,dy}{|x-y|^{n+2s}}.
 \end{aligned}
\end{equation}
For subgraphs, vertical integration expresses this variation through
the fractional mean curvature operator.
To write this operator, we extend $u$ and $b$ by zero outside $B'_2$ and set
\[
 G_{2s}(q)=\int_0^q(1+\tau^2)^{-(n+2s)/2}\,d\tau
\]
and define the fractional mean curvature operator by
\begin{equation}\label{e054}
 \langle\mathscr H_{2s}u,\varphi\rangle
 =\iint_{\R^{n-1}\times\R^{n-1}}
 G_{2s}\left(\frac{u(x')-u(y')}{|x'-y'|}\right)
 \frac{\varphi(x')-\varphi(y')}{|x'-y'|^{n-1+2s}}\,dx'\,dy'.
\end{equation}

For $x\in\partial E$, we define the nonlocal mean curvature by
\[
 H_{2s}[E](x):=\operatorname{p.v.}\int_{\R^n}
 \frac{\chi_{E^c}(y)-\chi_E(y)}{|x-y|^{n+2s}}\,dy,
\]
provided that the principal value exists. For a smooth bounded height, vertical integration gives
\begin{equation*}
 \begin{aligned}
 H_{2s}[\mathcal S_u](x',u(x'))
 &=\operatorname{p.v.}\int_{\R^n}
    \frac{\chi_{\mathcal S_u^c}(y)-\chi_{\mathcal S_u}(y)}{|(x',u(x'))-y|^{n+2s}}\,dy\\
 &=2\operatorname{p.v.}\int_{\R^{n-1}}
    G_{2s}\left(\frac{u(x')-u(y')}{|x'-y'|}\right)
    \frac{dy'}{|x'-y'|^{n-1+2s}}.
 \end{aligned}
\end{equation*}
Using antisymmetry in $x',y'$, we then obtain the identity
\[
 \langle\mathscr H_{2s}u,\varphi\rangle
 =\int_{\R^{n-1}}H_{2s}[\mathcal S_u](x',u(x'))\varphi(x')\,dx'.
\]
For $BV$ heights, we use the weak formulation \eqref{e054},
see \cite{ref16}.

To account for the change in the exterior data when replacing $E$ by $A$,
we introduce the correction term
\begin{equation}\label{e062}
 F(x)=2\int_{\R^n\setminus C_2}(\chi_H-\chi_E)(y)|x-y|^{-n-2s}\,dy.
\end{equation}
This function is smooth on any fixed inner cylinder and satisfies
$\|F\|_{C^k}\le C_kT$, where
\[
 T=\int_{\R^n\setminus C_2}|\chi_E-\chi_H|(y)(1+|y|)^{-n-2s}\,dy.
\]
For fixed $0<r<R$, the same estimate holds on $C_r$ with
$C_2$ replaced by $C_R$ in the definitions of $F$ and $T$,
with constants depending on $r$ and $R$.

The following proposition gives the weak equation for the height $u$.
Here $F$ accounts for the exterior data, while the two error terms come from
slices with $N(x')>1$.
The bounds on these errors will be used to pass to the limit in Section~\ref{decaysec}.

\begin{proposition}\label{heighteq}
If $E$ is stationary and satisfies the assumptions of Section~\ref{slicegraph}, then,
for test functions supported in a fixed inner base ball,
\begin{equation}\label{e064}
 \langle\mathscr H_{2s}u,\varphi\rangle
 +\int F(x',u(x'))\varphi(x')\,dx'
 =-\mathcal R(\varphi)-\int q(x')\varphi(x')\,dx',
\end{equation}
where $\mathcal R$ is a linear functional satisfying
\begin{equation}\label{heightremainder}
 |\mathcal R(\varphi)|\le Ch^{1-2s}
 \left(\int b\,dx'\right)\|\nabla\varphi\|_\infty,
\end{equation}
and
\begin{equation}\label{e065}
 |q(x')|\le Ch^2T b(x').
\end{equation}
\end{proposition}

Before proving Proposition~\ref{heighteq}, we compare $\mathscr H_{2s}$
with the linear operator $L$ defined by
\[
 \langle Lu,\varphi\rangle
 :=\iint_{\R^{n-1}\times\R^{n-1}}
 \frac{(u(x')-u(y'))(\varphi(x')-\varphi(y'))}
 {|x'-y'|^{n+2s}}\,dx'\,dy'.
\]
This is obtained by replacing $G_{2s}(q)$ with $q$ in \eqref{e054},
and $L$ is a positive multiple of $(-\Delta)^{1/2+s}$.
The next lemma bounds the difference in terms of the height and
total variation of $u$.
\begin{lemma}\label{linearize}
If $u$ is bounded and compactly supported in $BV(\R^{n-1})$, with
$\|u\|_\infty\le h$, then
\begin{equation}\label{e057}
 |\langle\mathscr H_{2s}u-Lu,\varphi\rangle|
 \le Ch^{1-2s}|Du|(\R^{n-1})\|\nabla\varphi\|_\infty.
\end{equation}
This estimate holds for every $\varphi\in C_c^1(\R^{n-1})$.
\end{lemma}
\begin{proof}
We set $\delta_\xi u(x')=u(x'+\xi)-u(x')$.
Since $G'_{2s}(q)-1=O(q^2)$ near zero and $|G'_{2s}|\le1$,
\[
 |G_{2s}(q)-q|\le C|q|\min\{1,q^2\}.
\]
Combining this bound with $|\delta_\xi u|\le2h$, the translation estimate
\eqref{bvtrans} and \eqref{e054}, we obtain
\begin{align*}
 |\langle\mathscr H_{2s}u-Lu,\varphi\rangle|
 &\le C\|\nabla\varphi\|_\infty\int_{\R^{n-1}}
 \frac{\min\{1,(2h/|\xi|)^2\}}{|\xi|^{n-1+2s}}
 \int_{\R^{n-1}}|\delta_\xi u|\,dx'\,d\xi\\
 &\le C|Du|(\R^{n-1})\|\nabla\varphi\|_\infty
 \int_0^\infty r^{-2s}\min\{1,(2h/r)^2\}\,dr.
\end{align*}
The last integral is $C_sh^{1-2s}$, which proves \eqref{e057}.
\end{proof}

To estimate the error caused by rearranging the vertical slices,
we compare the first variations of $A$ and $\mathcal S_u$ by setting
\[
 w_{x'}(r)=\chi_{A_{x'}}(r)-\chi_{(-\infty,u(x'))}(r).
\]
The definition of $u$ gives
\[
 \supp w_{x'}\subset[-h,h]
\]
and $\int w_{x'}\,dr=0$, while $b(x')=0$ implies $w_{x'}=0$.

\begingroup

For $x'\ne y'$, we set $d=|x'-y'|$ and
$k_d(q)=(d^2+q^2)^{-(n+2s)/2}$, and define
\begin{equation}\label{e059}
 \begin{aligned}
 Q(x',y')={}&\int w_{x'}(r)k_d(r-u(y'))\,dr
 -\int w_{y'}(r)k_d(u(x')-r)\,dr\\
 &-\iint w_{x'}(r)w_{y'}(\rho)k'_d(r-\rho)\,dr\,d\rho,
 \end{aligned}
\end{equation}
and
\[
 \mathcal R(\varphi)=\iint Q(x',y')
       (\varphi(x')-\varphi(y'))\,dx'\,dy'.
\]
The function $Q$ measures the change in the interaction between
two vertical slices, and its antisymmetry leads to the difference
$\varphi(x')-\varphi(y')$ in $\mathcal R(\varphi)$.
The following lemma estimates $Q$ and $\mathcal R$ to obtain the error bound
in Proposition~\ref{heighteq}.

\begin{lemma}\label{sliceerr}
Under the assumptions of Section~\ref{slicegraph}, $Q$ and $\mathcal R$ satisfy
\begin{enumerate}
\item[{(i)}] $\displaystyle Q(y',x')=-Q(x',y'),$
\item[{(ii)}] $\displaystyle
 |Q(x',y')|\le C(b(x')+b(y'))d^{1-n-2s}\min\{1,(h/d)^3\}.$\itemeqnum{e060}
\item[{(iii)}] For every $\varphi\in C_c^1(\R^{n-1})$, we have
\begin{equation*}
 |\mathcal R(\varphi)|\le Ch^{1-2s}\|b\|_{L^1(\R^{n-1})}
       \|\nabla\varphi\|_\infty.
\end{equation*}
\end{enumerate}
\end{lemma}
\endgroup
\begin{proof}
\textit{(i)} We set $\zeta_{x'}=\chi_{A_{x'}}$ and
$h_{x'}=\chi_{(-\infty,u(x'))}$. For $d=|x'-y'|>0$, the derivative
of the interaction under relative vertical translation is
\[
 J(A_{x'},A_{y'})
 =\iint\zeta_{x'}(r)(1-\zeta_{y'}(\rho))k'_d(r-\rho)\,dr\,d\rho.
\]
For half-lines, we integrate directly and obtain
\begin{align*}
 J(\mathcal S_{u,x'},\mathcal S_{u,y'})
 &=\int_{u(y')}^\infty k_d(u(x')-\rho)\,d\rho\\
 &=d^{1-n-2s}\left[c+G_{2s}\left(\frac{u(x')-u(y')}{d}\right)\right],
\end{align*}
where $c=\int_{-\infty}^0(1+t^2)^{-(n+2s)/2}\,dt$ and the constant
term cancels by antisymmetry. Since
$\zeta_{x'}=h_{x'}+w_{x'}$, we have
\[
 \zeta_{x'}(1-\zeta_{y'})-h_{x'}(1-h_{y'})
 =w_{x'}(1-h_{y'})-h_{x'}w_{y'}-w_{x'}w_{y'}.
\]
Integrating this identity in the half-line variables then gives \eqref{e059}.
Since $k_d$ is even and $k'_d$ is odd,
$Q(y',x')=-Q(x',y')$.

\medskip
\noindent\textit{(ii)} Integration by parts in $r$, using
$D\zeta_{x'}=-\sum_i\epsilon_i\delta_{r_i}$, gives a bound with $N(x')$.
The same calculation in $\rho$ gives a bound with $N(y')$, so taking the smaller
of the two bounds yields
\[
 |J(A_{x'},A_{y'})|
 \le C\min\{N(x'),N(y')\}d^{1-n-2s}.
\]
If $b(x')+b(y')=0$, then $Q=0$, while otherwise
$\min\{N(x'),N(y')\}+1\le C(b(x')+b(y'))$.
Thus, in either case,
\[
 |Q(x',y')|\le C(b(x')+b(y'))d^{1-n-2s}.
\]
To improve this bound when $d>h$, we use the cancellation and support properties
\[
 \int w_{x'}=0,\quad \supp w_{x'}\subset[-h,h],\quad
 \|w_{x'}\|_1\le2h\,\chi_{\{b(x')>0\}},\quad
 \sup_{|q|\le2h}|k'_d(q)|\le Chd^{-n-2s-2}.
\]
For the first term in \eqref{e059}, these properties give
\begin{align*}
 \left|\int w_{x'}(r)k_d(r-u(y'))\,dr\right|
 &=\left|\int w_{x'}(r)
       [k_d(r-u(y'))-k_d(-u(y'))]\,dr\right|\\
 &\le Ch^3d^{-n-2s-2}b(x').
\end{align*}
The other linear term is estimated in the same way, while the product
term is bounded by $Ch^3d^{-n-2s-2}(b(x')+b(y'))$.

\medskip
\noindent\textit{(iii)} Using \eqref{e060} in the definition of $\mathcal R$
and splitting the radial integral at $h$, we obtain
\begin{align*}
 |\mathcal R(\varphi)|
 &\le C\|\nabla\varphi\|_\infty\int b
 \left(\int_0^h r^{-2s}\,dr+h^3\int_h^\infty r^{-3-2s}\,dr\right)\\
 &\le Ch^{1-2s}\left(\int b\right)\|\nabla\varphi\|_\infty.
\end{align*}
Since $0<s<1/2$, both radial integrals are finite, so the integral
defining $\mathcal R(\varphi)$ is absolutely convergent and (iii) follows.
\end{proof}

\par\medskip
We now prove Proposition~\ref{heighteq} by applying vertical variations.
The error from the slices is controlled by Lemma~\ref{sliceerr}, while
the exterior interaction contributes the field $F$ in \eqref{e062}.

\begin{proof}[Proof of Proposition~\ref{heighteq}]
For the vertical variation, take $V(x',r)=\varphi(x')\zeta(r)e_n$, with
$\zeta=1$ near $[-h,h]$ and compact support in $(-2,2)$,
and $\supp\varphi\Subset B'_2$. Then
\[
 r_i^\tau(x')=r_i(x')+\tau\varphi(x'),\qquad
 u^\tau(x')=u(x')+\tau\varphi(x')
\]
for small $\tau$. Applying \eqref{firstvar} and Lemma~\ref{sliceerr}
to this variation, we obtain
\[
 \delta P_{2s}(A)[V]
 =\langle\mathscr H_{2s}u,\varphi\rangle+\mathcal R(\varphi).
\]
Since $E=A$ in $C_2$ and $\supp V\subset C_2$, the exterior
interaction gives
\[
 \delta P_{2s}(E)[V]-\delta P_{2s}(A)[V]
 =\int\varphi(x')\sum_i\epsilon_i(x')F(x',r_i(x'))\,dx'.
\]
Combining these identities with stationarity, we obtain
\begin{equation}\label{slicevar}
 0=\langle\mathscr H_{2s}u,\varphi\rangle+\mathcal R(\varphi)
       +\int\varphi\sum_i\epsilon_iF(x',r_i)\,dx'.
\end{equation}
To separate $F(x',u)$ from the sum, we set
\[
 q(x')=\sum_i\epsilon_iF(x',r_i)-F(x',u).
\]
If $N(x')=1$, then $q(x')=0$.
Otherwise $N(x')\ge3$, and the identities
$\sum_i\epsilon_i=1$ and $\sum_i\epsilon_ir_i=u$ cancel the
constant and linear terms in Taylor's formula.
The bound $\|F\|_{C^2}\le CT$, established after \eqref{e062}, therefore gives
\[
 |q(x')|\le CT\left(\sum_i r_i^2+u^2\right)
 \le CTh^2(N(x')+1)\le CTh^2b(x').
\]
Substitution in \eqref{slicevar} proves \eqref{e064}--\eqref{e065}.
\end{proof}

\begingroup
\section{Energy comparison and quadratic expansion}\label{energysec}
\label{locenergy}\label{quadratic}
In this section, we compare the localized energy of $E$ with that of
a half-space using the Lipschitz approximations constructed in
Section~\ref{graphsec}. To make this comparison, we control the
approximation error by Lemma~\ref{e068} and the contribution of the
exterior data by Proposition~\ref{e074}. For the resulting graphs,
Proposition~\ref{expansion} gives a quadratic expansion, which yields
the energy convergence in Corollary~\ref{quadlimit}. These estimates
will be combined in Section~\ref{decaysec} to prove decay of the
density excess.
\par\endgroup

Let $\psi$ be a smooth radial nonincreasing cutoff with
\[
 \psi\in C_c^\infty(B_2),\qquad 0\le\psi\le1,\qquad
 \psi=1\quad\text{on }B_1.
\]
On $\R^{n+1}_+$, the cutoff $\psi$ defines the energy and its
bilinear form
\begingroup
\begin{align*}
 \mathbf E_\psi(v)&=\frac{d_s}{2}\int_{\R^{n+1}_+}\psi z^a|\nabla v^e|^2\,d\bx,\\
 \mathbf B_\psi(v,w)&=\frac{d_s}{2}\int_{\R^{n+1}_+}
 \psi z^a\nabla v^e\cdot\nabla w^e\,d\bx.
\end{align*}
\endgroup
For a set $F$, the notation $\mathbf E_\psi(F)$ means
$\mathbf E_\psi(v_F)$.
To measure the contribution of the exterior data, we also set
\begin{equation}\label{weightedmass}
 M(g)=\int_{\R^n}\frac{|g(x)|}{(1+|x|)^{n+2s}}\,dx.
\end{equation}

Even if two sets agree in a large ball, their localized energies
may differ because of the data outside the ball.
The next estimate bounds this difference by $\eta^2R^{\beta-2s}$
when both boundaries stay close to the same plane on exterior annuli.

\begin{proposition}\label{e074}
Let $F_1,F_2\subset\R^n$, $0<\beta<2s$, $R\ge8$, and $\eta,C_0>0$.
Assume that
\begin{enumerate}
\item[{(i)}] $F_1\cap D_R=F_2\cap D_R$ a.e. and $M(v_{F_1}-v_H)\le C_0\eta$.
\item[{(ii)}] for $i=1,2$ and every $\rho\ge R$,
\[
 (F_i\triangle H)\cap(D_{2\rho}\setminus D_\rho)
 \subset\{|x_n|\le C_0\eta\rho^{1+\beta}\}\quad\text{a.e.}
\]
\end{enumerate}
Then
\begin{equation}\label{e075}
 |\mathbf E_\psi(F_1)-\mathbf E_\psi(F_2)|\le C\eta^2R^{\beta-2s},
\end{equation}
where $C=C(n,s,\beta,\psi,C_0)$.
\end{proposition}

We next compare the energy of a small graph with that of $H$.
The first-order term vanishes by reflection across $\{x_n=0\}$, so we
estimate the quadratic term and the remainder in the following proposition.

\begin{proposition}\label{expansion}
For every $M<\infty$, there is a continuous quadratic form $Q_\psi$ on
the functions in $H^{1/2+s}(\R^{n-1})$ supported in $B'_M$ such that, if
$u$ is supported in $B'_M$, \mbox{$h=\|u\|_\infty\le1$}, and
$\lambda=\Lip(u)\le1/4$, then
\begin{equation*}
 |\mathbf E_\psi(\mathcal S_u)-\mathbf E_\psi(H)-Q_\psi(u)|
 \le C_{\psi,M}(\lambda+h^{1-2s})\|u\|_{H^{1/2+s}}^2.
\end{equation*}
The forms for different $M$ agree on their common domain.
\end{proposition}

We next apply this expansion to Lipschitz heights whose Lipschitz constants
tend to zero and whose normalized heights converge strongly in $H^{1/2+s}$.
The following corollary gives the corresponding energy convergence.

\begin{corollary}\label{quadlimit}
We suppose that $\eta_j\downarrow0$, all $w_j$ have a common compact
support, and
\[
 w_j/\eta_j\longrightarrow v\text{ strongly in }H^{1/2+s}.
\]
Assume also that $\|w_j\|_\infty=O(\eta_j)$ and
$\Lip(w_j)\longrightarrow0$.
Then
\begin{equation*}
 \frac{\mathbf E_\psi(\mathcal S_{w_j})-\mathbf E_\psi(H)}{\eta_j^2}
 \longrightarrow Q_\psi(v).
\end{equation*}
\end{corollary}
\begin{proof}
We set $v_j=w_j/\eta_j$, $h_j=\|w_j\|_\infty$ and $\lambda_j=\Lip(w_j)$.
Since $Q_\psi$ is a quadratic form, we have $Q_\psi(w_j)=\eta_j^2Q_\psi(v_j)$, and
Proposition~\ref{expansion} gives
\[
 \left|\frac{\mathbf E_\psi(\mathcal S_{w_j})-\mathbf E_\psi(H)}{\eta_j^2}
 -Q_\psi(v_j)\right|
 \le C(\lambda_j+h_j^{1-2s})\|v_j\|_{H^{1/2+s}}^2.
\]
Since $v_j\to v$ strongly in $H^{1/2+s}$, the right-hand side tends to zero
and continuity of $Q_\psi$ gives $Q_\psi(v_j)\to Q_\psi(v)$, proving the claim.
\end{proof}

To prove Proposition~\ref{expansion}, we first write the localized
extension energy as a double integral.
For this purpose, we set $D_\psi(\bx)=\operatorname{div}(z^a\nabla\psi)(\bx)$ and
\[
 \mathcal B_\psi(x,y)=\frac{d_s}{2}\int_{\R^{n+1}_+}
 D_\psi(\xi,z)\mathbf K_{n,s}(\xi-x,z)\mathbf K_{n,s}(\xi-y,z)\,d\xi\,dz.
\]
Since $\psi$ is smooth and even in $z$, $z^{-a}D_\psi$ is smooth
and compactly supported.
We also use the identity \cite[Lemma~2.12]{ref26}
relating the weighted conormal derivative to the fractional Laplacian,
\[
 \Lambda^{(2s)}v=-\lim_{z\downarrow0}z^a\partial_zv^e
 =\frac1{d_s}(-\Delta)^sv
 =\frac{\gamma_{n,s}}{d_s}\operatorname{p.v.}
 \int_{\R^n}\frac{v(x)-v(y)}{|x-y|^{n+2s}}\,dy.
\]
These identities give the double-integral representation in the following lemma,
whose kernel bound also controls the energy error when $E$ is replaced by its
Lipschitz approximation.

\begin{lemma}\label{e068}
If $|v|=1$ a.e. in $\R^n$ and $v$ has finite local extension energy, then
\begin{equation}\label{e069}
 \mathbf E_\psi(v)=\iint_{\R^n\times\R^n}
 (v(x)-v(y))^2K_\psi(x,y)\,dx\,dy,
\end{equation}
where
\begin{equation}\label{e070}
 K_\psi(x,y)=\frac{\gamma_{n,s}}8
 \frac{\psi(x,0)+\psi(y,0)}{|x-y|^{n+2s}}-\frac14\mathcal B_\psi(x,y).
\end{equation}
This kernel satisfies $|K_\psi(x,y)|\le C_\psi|x-y|^{-n-2s}$. In particular,
\[
 |\mathbf E_\psi(E)-\mathbf E_\psi(F)|\le C_\psi P_{2s}(E\triangle F,\R^n).
\]
\end{lemma}
\begin{proof}
Applying Green's formula with $u=v^e$, we obtain
\[
 \int\psi z^a|\nabla u|^2
 =\int_{\R^n}\psi(x,0)v(x)\Lambda^{(2s)}v(x)\,dx
 +\frac12\int D_\psi u^2.
\]
Here the boundary term from $\psi$ vanishes because
$z^a\partial_z\psi=O(z^{2-2s})$.
Substituting the integral formula for $\Lambda^{(2s)}v$ and using $v^2=1$,
we symmetrize the resulting double integral in $x$ and $y$ and multiply
by $d_s/2$ to obtain the first term in \eqref{e070}.
For the interior integral, the fact that the Poisson kernel has integral one gives
\[
 u(\xi,z)^2=1-\frac12\iint
 \mathbf K_{n,s}(\xi-x,z)\mathbf K_{n,s}(\xi-y,z)(v(x)-v(y))^2\,dx\,dy.
\]
Substituting this identity into the interior integral and using
$\int D_\psi=0$, we obtain the remaining term in \eqref{e070},
which proves \eqref{e069}.

To bound the kernel, we set $d=|x-y|$ and use the Poisson kernel formula to obtain
\[
 \int_{\R^n}\mathbf K_{n,s}(\xi-x,z)\mathbf K_{n,s}(\xi-y,z)\,d\xi
 \le C\frac{z^{2s}}{(d^2+z^2)^{(n+2s)/2}}.
\]
Combining this with $|D_\psi|\le Cz^a\chi_{B_2^+}$, we obtain
\[
 |\mathcal B_\psi(x,y)|\le C\int_0^2z(d^2+z^2)^{-(n+2s)/2}\,dz
 \le Cd^{-n-2s}.
\]
Together with \eqref{e070}, this gives the stated bound for $K_\psi$.

To compare the energies of $E$ and $F$, we note that
\[
 \bigl|(v_E(x)-v_E(y))^2-(v_F(x)-v_F(y))^2\bigr|
 \le 4|\chi_{E\triangle F}(x)-\chi_{E\triangle F}(y)|.
\]
Integrating this inequality against $|K_\psi(x,y)|$ and using
\eqref{e069} and the kernel bound, we obtain the last estimate.
\end{proof}

We next estimate the interaction between the traces $g$ and $h$
when $h$ vanishes in $D_8$.
\begin{lemma}\label{e071}
Let $g,h$ be bounded traces, with $g^e$ of finite weighted energy near
$\supp\psi$. If $h=0$ in $D_8$, then
\[
 |\mathbf B_\psi(g,h)|\le C_\psi M(g)M(h).
\]
\end{lemma}
\begin{proof}
We set $V=h^e$. Since $h=0$ in $D_8$, differentiating the Poisson
kernel gives, on $B_2^+$,
\[
 |\nabla_\xi V|\le Cz^{2s}M(h),\qquad
 |\partial_zV|\le Cz^{2s-1}M(h),\qquad
 |\Lambda^{(2s)}h|\le CM(h)\quad\text{on }D_2.
\]
Green's formula yields
\[
 \mathbf B_\psi(g,h)=\frac{d_s}{2}\left[
 \int\psi(x,0)g(x)\Lambda^{(2s)}h(x)\,dx
 -\int z^ag^e\nabla\psi\cdot\nabla V\,d\bx\right].
\]
The bound for $\Lambda^{(2s)}h$ controls the boundary term by $CM(g)M(h)$.
For the interior term, the derivative bounds above, together with
$a+2s=1$ and $\partial_z\psi=O(z)$, give
\[
 z^a|\nabla\psi\cdot\nabla V|\le CzM(h).
\]
We also have the Poisson kernel estimate
\[
 \int_{B_2^+}z\mathbf K_{n,s}(\xi-x,z)\,d\xi\,dz
 \le C(1+|x|)^{-n-2s}.
\]
Using these two estimates and Fubini's theorem, we bound the interior
term by $CM(h)\allowbreak M(g)$ as well, which proves the claim.
To justify the use of Green's formula, we first integrate over
$z>\varepsilon$ and then pass to the limit as $\varepsilon\downarrow0$
using the same bounds.
\end{proof}

To control the interaction with the reference half-space, we define
\[
 b_\psi(y)=\frac{d_s}{2}\int_{\R^{n+1}_+}
 \psi z^a\nabla v_H^e(\xi,z)\cdot\nabla_{(\xi,z)}\mathbf K_{n,s}(\xi-y,z)\,d\xi\,dz.
\]
Reflection gives $b_\psi(y',0)=0$.
We use this identity together with bounds for $b_\psi$ and
$\partial_{y_n}b_\psi$ to prove the following estimate.

\begin{lemma}\label{e072}
The function $b_\psi$ defined above satisfies, for $|y|\ge8$,
\begin{equation}\label{e073}
 |b_\psi(y)|\le C|y_n||y|^{-n-2s-2}.
\end{equation}
\end{lemma}
\begin{proof}
Reflection in $x_n$ changes $v_H^e$ to $-v_H^e$ and leaves the radial
cutoff unchanged, so changing variables in the defining integral gives
\[
 b_\psi(y',-y_n)=-b_\psi(y',y_n),\qquad b_\psi(y',0)=0.
\]
For $|y|\ge4$ and $(\xi,z)\in B_2^+$, the kernel formula gives
\begin{align*}
 \nabla_\xi \mathbf K_{n,s}(\xi-y,z)&=O(z^{2s}|y|^{-n-2s-1}),\\
 \partial_z\mathbf K_{n,s}(\xi-y,z)&=2s\sigma_{n,s}z^{2s-1}|y|^{-n-2s}
 +O(z^{2s-1}|y|^{-n-2s-1}),
\end{align*}
where each $y$-derivative adds a factor $|y|^{-1}$ to the remainder bounds.
Since $\partial_zv_H^e$ is odd in $x_n$, we have
\[
 d_ss\sigma_{n,s}\int\psi(\bx)\partial_zv_H^e(\bx)\,d\bx=0.
\]
The one-dimensional form of the extension also gives
\[
 \int_{B_2^+}\bigl(z|\nabla_xv_H^e|+|\partial_zv_H^e|\bigr)\,d\bx<\infty.
\]
This allows us to differentiate under the integral, so the cancellation
of the leading term and the remainder bounds give
\[
 |b_\psi(y)|\le C|y|^{-n-2s-1},\qquad
 |\partial_{y_n}b_\psi(y)|\le C|y|^{-n-2s-2}.
\]
For $|y|\ge8$ and $|y_n|\le|y|/2$, we have $|y'|\ge\sqrt3|y|/2$,
so the derivative bound applies along the segment from $(y',0)$ to $y$.
Using $b_\psi(y',0)=0$, we obtain
\[
 |b_\psi(y)|
 =\left|\int_0^{y_n}\partial_{y_n}b_\psi(y',t)\,dt\right|
 \le C|y_n||y|^{-n-2s-2}.
\]
If $|y_n|>|y|/2$, the bound for $b_\psi$ instead gives
\[
 |b_\psi(y)|\le C|y|^{-n-2s-1}
 \le 2C|y_n||y|^{-n-2s-2}.
\]
This proves \eqref{e073}.
\end{proof}

\par\medskip
We now combine the preceding interaction estimates to prove
Proposition~\ref{e074}.

\begin{proof}[Proof of Proposition~\ref{e074}]
On $A_\rho=D_{2\rho}\setminus D_\rho$, any trace difference $g_0$
in the statement is bounded and supported in
$|x_n|\le h_\rho=C_0\eta\rho^{1+\beta}$,
so integration in the vertical direction gives
\[
 \int_{A_\rho}|g_0|\le C\eta\rho^{n+\beta},\qquad
 \int_{A_\rho}|g_0||x_n|\le C\eta^2\rho^{n+1+2\beta},
\]
and since $h_\rho>2\rho$ implies $\eta\rho^\beta\ge c$,
the same bounds hold in that case. With $g=v_{F_1}-v_H$ and
$h=v_{F_2}-v_{F_1}$, we have $h=0$ in $D_R$, so these bounds and
Lemma~\ref{e072} give
\begin{align*}
 M(h)&\le C\eta\sum_{k=0}^\infty(2^kR)^{\beta-2s}
 \le C\eta R^{\beta-2s},\\
 |\mathbf B_\psi(v_H,h)|&\le\int_{D_R^c}|b_\psi(y)||h(y)|\,dy
 \le C\eta^2\sum_{k=0}^\infty(2^kR)^{2\beta-1-2s}
 \le C\eta^2R^{2\beta-1-2s},
\end{align*}
where $\beta<2s$ and $2\beta-1-2s<0$ ensure convergence of both series.
By bilinearity,
\[
 \mathbf E_\psi(F_2)-\mathbf E_\psi(F_1)
 =2\mathbf B_\psi(v_H,h)+2\mathbf B_\psi(g,h)+\mathbf B_\psi(h,h).
\]
For the other two terms, we use $M(g)\le C_0\eta$ and Lemma~\ref{e071} to obtain
\[
 \begin{aligned}
 |\mathbf B_\psi(g,h)|&\le CM(g)M(h)\le C\eta^2R^{\beta-2s},\\
 |\mathbf B_\psi(h,h)|&\le CM(h)^2\le C\eta^2R^{2(\beta-2s)}.
 \end{aligned}
\]
Combining these estimates and using $\beta<2s<1$ and $R\ge1$,
we obtain \eqref{e075}.
\end{proof}

\par\medskip
We next expand the localized energy around $H$ to prove
Proposition~\ref{expansion}.

\begin{proof}[Proof of Proposition~\ref{expansion}]
For smooth $u\ne0$, we apply \eqref{e069} to $\mathcal S_{\tau u}$
and make the following changes of variables to fix the integration domain
\[
 x=(x',r+\tau u(x')),\qquad y=(y',\rho+\tau u(y')),
\]
both with Jacobian determinant one. In these coordinates, the phase difference satisfies
\[
 |v_{\mathcal S_{\tau u}}(x)-v_{\mathcal S_{\tau u}}(y)|^2
 =4\,\chi_{\{r\rho<0\}}.
\]
Since $\psi$ is radial, reflection in $x_n$ yields

\[
 \mathbf E_\psi(\mathcal S_{-\tau u})=\mathbf E_\psi(\mathcal S_{\tau u}),
 \qquad
 \left.\frac{d}{d\tau}\mathbf E_\psi(\mathcal S_{\tau u})\right|_{\tau=0}=0.
\]

We write $\mathbf E_\psi(\mathcal S_{\tau u})=I_u(\tau)+J_u(\tau)$,
where $I_u$ and $J_u$ are the contributions
of the first and second terms in \eqref{e070}, respectively.
Set $d=|x'-y'|$, $\delta=u(x')-u(y')$ and
$k_d(t)=(d^2+t^2)^{-(n+2s)/2}$.
Since $|\delta|\le\lambda d\le d/4$, we scale the vertical variables and obtain,
for $0\le k\le3$ and $0\le\tau\le1$,
\begin{equation*}
 \int_{\{r\rho<0\}}|k_d^{(k)}(r-\rho+\tau\delta)|\,dr\,d\rho
 \le Cd^{2-n-2s-k}.
\end{equation*}

To estimate $I_u$, we set $t=r-\rho+\tau\delta$ and differentiate twice to obtain
\[
 \begin{aligned}
 \frac{d^2}{d\tau^2}\bigl[\psi(x,0)k_d(t)\bigr]
 ={}&\delta^2\psi(x,0)k_d''(t)
      +2u(x')\delta\,\partial_{x_n}\psi(x,0)k_d'(t)\\
 &+u(x')^2\partial_{x_n}^2\psi(x,0)k_d(t).
 \end{aligned}
\]
The term with $\psi(y,0)$ has the same form,
and we integrate both terms in $r,\rho$ and apply Young's inequality to the mixed terms.
For $d\ge1$, the compact support of $\psi$ gives the integrable kernel
$Cd^{1-n-2s}$, so we obtain
\[
 \begin{aligned}
 |I_u''(\tau)|
 &\le C\iint_{d<1}\left[\delta^2d^{-n-2s}
          +(u(x')^2+u(y')^2)d^{2-n-2s}\right]dx'\,dy'
          +C\|u\|_2^2\\
 &\le C_{\psi,M}\|u\|_{H^{1/2+s}}^2,
 \end{aligned}
\]
where the last line uses $\int_0^1r^{-2s}\,dr<\infty$.
Differentiating once more and using $|u(x')|,\allowbreak |u(y')|\le h$ and
$|\delta|^3d^{-n-2s-1}\le\lambda\delta^2d^{-n-2s}$, we obtain
\[
 \sup_{0\le\tau\le1}|I_u''(\tau)-I_u''(0)|
 \le C_{\psi,M}(\lambda+h)\|u\|_{H^{1/2+s}}^2.
\]

To estimate $J_u$, we first show that, for $d_0=|x-y|\le1$ and
\mbox{$k=|\alpha|+|\zeta|\le3$},
\begin{equation}\label{e079}
 |D_x^\alpha D_y^\zeta\mathcal B_\psi(x,y)|
 \le Cd_0^{2-n-2s-k}.
\end{equation}
For $z<d_0$, we split the $\xi$-integral using smooth cutoffs near $x$
and $y$. Near $x$, integration by parts moves derivatives from
$\mathbf K_{n,s}(\xi-x,z)$ onto $\mathbf K_{n,s}(\xi-y,z)$, $D_\psi$ and the cutoff.
We argue similarly near $y$ and estimate directly away from both points.
In all three regions, each derivative contributes a factor $Cd_0^{-1}$.
For $z\ge d_0$, each derivative instead contributes a factor $Cz^{-1}$.
Combining these estimates with the Poisson convolution bound and $a+2s=1$, we obtain
\[
 \begin{aligned}
 |D_x^\alpha D_y^\zeta\mathcal B_\psi(x,y)|
 &\le Cd_0^{-n-2s-k}\int_0^{d_0}z\,dz
       +C\int_{d_0}^2z^{1-n-2s-k}\,dz\\
 &\le Cd_0^{2-n-2s-k}.
 \end{aligned}
\]
For $d\le1$, $k=2,3$ and $0\le j\le k$,
integrating this estimate in the vertical variables gives
\[
 \int_{\{r\rho<0\}}
 |\partial_{x_n}^j\partial_{y_n}^{k-j}\mathcal B_\psi(x,y)|\,dr\,d\rho
 \le C(d^{4-n-2s-k}+1),
\]
while for $d\ge1$, the Poisson kernel gives integrable decay.

Using the second derivative bound for $d<h$ and the third derivative
bound for $h\le d<1$, together with $2|u(x')u(y')|\le u(x')^2+u(y')^2$, we obtain
\begin{align*}
 |J_u''(\tau)-J_u''(0)|
 &\le C\iint_{d<h}(u(x')^2+u(y')^2)d^{2-n-2s}\,dx'\,dy'\\
 &\quad+Ch\iint_{h\le d<1}(u(x')^2+u(y')^2)d^{1-n-2s}\,dx'\,dy'
       +Ch\|u\|_2^2\\
 &\le C\|u\|_2^2\left(\int_0^h r^{-2s}\,dr
             +h\int_h^1r^{-1-2s}\,dr+h\right)\\
 &\le C_{\psi,M}h^{1-2s}\|u\|_2^2.
\end{align*}

We define the quadratic form
\[
 Q_\psi(u):=\left.\frac12\frac{d^2}{d\tau^2}
              \mathbf E_\psi(\mathcal S_{\tau u})\right|_{\tau=0},
\]
which satisfies $|Q_\psi(u)|\le C_{\psi,M}\|u\|_{H^{1/2+s}}^2$.
It therefore extends continuously to the stated space, and its value
is independent of the support ball.
Combining Taylor's formula with the preceding estimates and
$h\le h^{1-2s}$, we obtain

\[
 \begin{aligned}
 &\mathbf E_\psi(\mathcal S_u)-\mathbf E_\psi(H)-Q_\psi(u)\\
 &\qquad=\int_0^1(1-\tau)\left[
 \frac{d^2}{d\tau^2}\mathbf E_\psi(\mathcal S_{\tau u})-2Q_\psi(u)
 \right]\,d\tau,
 \end{aligned}
\]
\[
 \left|\mathbf E_\psi(\mathcal S_u)-\mathbf E_\psi(H)-Q_\psi(u)\right|
 \le C_{\psi,M}(\lambda+h^{1-2s})\|u\|_{H^{1/2+s}}^2.
\]

Finally, for Lipschitz $u$, we take smooth mollifications $u_\epsilon$
with the same height and Lipschitz bounds.
Since $u_\epsilon\to u$ in $H^{1/2+s}$, Lemma~\ref{interp} yields
\[
 P_{2s}(\mathcal S_{u_\epsilon}\triangle\mathcal S_u,\R^n)
 \le C_{M,\lambda}\|u_\epsilon-u\|_1^{1-2s}\longrightarrow0.
\]
Lemma~\ref{e068} and continuity of $Q_\psi$ then allow us to pass to the limit
and complete the proof.
\end{proof}

\section{Proof of Theorem~\texorpdfstring{\ref{decay}}{1.4}}\label{decaysec}\label{blowup}\label{energyend}
{We prove Theorem~\ref{decay} by rescaling the height and identifying an
affine limit. This combines the affine limit argument of Caffarelli,
Roquejoffre and Savin \cite{ref8} with the variational blow-up
approach of Wang \cite{ref35}.} {The weak height equation gives the equation satisfied by the limit,
and the energy comparison in Section~\ref{energysec} yields the decay
of the density excess.}

Let $E$ satisfy the assumptions of Theorem~\ref{decay}, and fix
$0<\beta<2s$.
{We choose an open set $\Omega_0\Subset\Omega$ containing the compact
set on which the conclusion is required and set}
\[
 d(q)=\dist(q,\partial\Omega_0),\qquad
 \varepsilon(r)=\sup_{q\in\partial E\cap\Omega_0}
 [\Th_E(q,rd(q))-1],
\]
{where $d$ is $1$-Lipschitz and $\varepsilon(r)\to0$ by
Lemma~\ref{unifflat}. We take $r_0>0$ sufficiently small that the balls
used below lie in a fixed compact subset of $\Omega$.}

By Theorem~\ref{heighttilt}, it suffices to prove that
$\varepsilon(r)\le C_\beta r^{2\beta}$ for small $r$.
{Suppose that this estimate fails, that is,
$\limsup_{r\downarrow0}\varepsilon(r)/r^{2\beta}=\infty$.}

{The following lemma provides a sequence of rescaled sets with
uniform height bounds on each fixed ball.}

\begingroup

\begin{lemma}\label{badscale}
Assume that $\limsup_{r\downarrow0}\varepsilon(r)/r^{2\beta}=\infty$.
Then there exist $r_j\downarrow0$, $p_j\in\partial E\cap\Omega_0$,
and rotations $O_j$ such that, with
\[
 \eta_j=\sqrt{\varepsilon(r_j)}>0,\qquad
 \rho_j=r_jd(p_j),\qquad E_j=O_j\bigl((E-p_j)/\rho_j\bigr),
\]
the following hold.
\begin{enumerate}
\item[{(i)}] We have $\eta_j\to0$, $\eta_j/r_j^\beta\to\infty$, and
\begin{equation}\label{e083}
 \varepsilon(Rr_j)\le2R^{2\beta}\eta_j^2
\end{equation}
for $1\le R\le r_0/r_j$, and
\begin{equation}\label{e084}
 \Th_{E_j}(0,1)-1\ge\tfrac12\eta_j^2.
\end{equation}
\item[{(ii)}] {For all large $j$, we have}
\begin{equation}\label{e085}
 (E_j\triangle H)\cap D_R\subset
 \{|x_n|\le C_\beta\eta_jR^{1+\beta}\}\quad{\text{a.e.}}
\end{equation}
for every $R\ge1$. {Moreover, for every fixed $R\ge1$ and all sufficiently large $j$,}
\begin{equation}\label{e086}
 \sup_{\partial E_j\cap C_R}|x_n|
 +\left(\int_{\partial^*E_j\cap C_R}
        (1-\nu_{E_j}\cdot e_n)\,d\HH^{n-1}\right)^{1/2}
 \le C(R)\eta_j.
\end{equation}
\end{enumerate}
\end{lemma}
\endgroup
\begin{proof}
\textit{(i)} We set $f(r)=\varepsilon(r)r^{-2\beta}$ and choose
$t_j\downarrow0$ and $r_j\in[t_j,r_0]$ such that
\[
 f(r_j)\ge\frac12\sup_{t_j\le r\le r_0}f(r)\longrightarrow\infty.
\]
{Since $f$ is bounded on every $[t,r_0]$ with $t>0$, we have $r_j\to0$,
and the definition $\eta_j^2=\varepsilon(r_j)$ gives}
$\eta_j\to0$, $\eta_j/r_j^\beta\to\infty$ and
$f(Rr_j)\le2f(r_j)$ for $1\le R\le r_0/r_j$, which proves \eqref{e083}.
{By the definition of $\varepsilon(r_j)$, we may choose $p_j$ so that}
\[
 \Th_E(p_j,r_jd(p_j))-1\ge\tfrac12\varepsilon(r_j),\qquad
 \rho_j=r_jd(p_j).
\]
After rescaling, we obtain \eqref{e084}.

\medskip
\noindent\textit{(ii)} Since $d$ is $1$-Lipschitz, for
$q\in\partial E\cap D_{AR\rho_j}(p_j)$ and $ARr_j\le1/4$, we have
\[
 \tfrac34d(p_j)\le d(q)\le\tfrac54d(p_j),\qquad
 \widetilde r:=\frac{AR\rho_j}{d(q)}\le2ARr_j.
\]
Thus, for $1\le R\le c/r_j$ with $c$ fixed and small,
\[
 \Th_E(q,AR\rho_j)-1
 \le\varepsilon(2ARr_j)
 \le C_A\eta_j^2R^{2\beta}.
\]
{Applying Theorem~\ref{heighttilt} to the rescaled sets, we obtain
$\nu_R\in\mathbb S^{n-1}$ such that}
\begin{align*}
 \sup_{\partial E_j\cap D_R}|x\cdot\nu_R|
 &\le C\eta_jR^{1+\beta},\\
 \int_{\partial^*E_j\cap D_R}(1-\nu_{E_j}\cdot\nu_R)\,d\HH^{n-1}
 &\le C\eta_j^2R^{n-1+2\beta}.
\end{align*}
With $\mu_j=\HH^{n-1}\llcorner\partial^*E_j$, the lower area bound
\eqref{e029} gives $\mu_j(D_t)\ge c_0t^{n-1}$ for
$1\le t\le T\le2t$ and $T\le c/r_j$. We therefore obtain
\begin{align*}
 |\nu_T-\nu_t|^2
 &\le\frac{2}{\mu_j(D_t)}\int_{D_t}
   \bigl(|\nu_{E_j}-\nu_t|^2+|\nu_{E_j}-\nu_T|^2\bigr)\,d\mu_j\\
 &\le Ct^{1-n}\eta_j^2T^{n-1+2\beta}
 \le C\eta_j^2T^{2\beta}.
\end{align*}
{After a rotation, we may assume that $\nu_1=e_n$. For $1\le R\le c/r_j$,
we choose $m\ge0$ with $2^m\le R<2^{m+1}$ and sum the preceding bounds to obtain}
\begin{align*}
 |\nu_R-e_n|
 &\le |\nu_R-\nu_{2^m}|
       +\sum_{k=0}^{m-1}|\nu_{2^{k+1}}-\nu_{2^k}|\\
 &\le C\eta_j\left(R^\beta+\sum_{k=0}^{m-1}2^{(k+1)\beta}\right)
 \le C_\beta\eta_jR^\beta.
\end{align*}
{Combining this bound with the height estimate above, we obtain,
for $1\le R\le c/r_j$,}
\[
 \sup_{\partial E_j\cap D_R}|x_n|
 \le\sup_{\partial E_j\cap D_R}|x\cdot\nu_R|+R|\nu_R-e_n|
 \le C_\beta\eta_jR^{1+\beta}.
\]
For a fixed small $\delta>0$, if $\eta_jR^\beta<\delta$, this height bound
and the phase agreement in Lemma~\ref{unifflat}(ii) imply
\[
 \chi_{E_j}=\chi_H\quad\text{a.e. in }
 D_R\cap\{|x_n|>C_\beta\eta_jR^{1+\beta}\}.
\]
If $\eta_jR^\beta\ge\delta$, we take $C_\beta\ge\delta^{-1}$ and obtain
\[
 D_R\subset\{|x_n|\le R\}
 \subset\{|x_n|\le C_\beta\eta_jR^{1+\beta}\}.
\]
Thus \eqref{e085} holds for $1\le R\le c/r_j$.
For $R>c/r_j$, we have
\[
 \inf_{R>c/r_j}\eta_jR^\beta
 =c^\beta\frac{\eta_j}{r_j^\beta}\longrightarrow\infty.
\]
For all large $j$, the same inclusions therefore hold for every $R>c/r_j$,
which proves \eqref{e085} for all $R\ge1$.

Finally, for unit vectors $v,w,e$,
\[
 1-v\cdot e\le2(1-v\cdot w)+|w-e|^2.
\]
{For fixed $R\ge1$ and $j$ large enough that $2R\le c/r_j$,
we apply this inequality with $C_R\subset D_{2R}$ and use the upper
area bound \eqref{e029} to obtain}
\begin{align*}
 \int_{C_R}(1-\nu_{E_j}\cdot e_n)\,d\mu_j
 &\le2\int_{D_{2R}}(1-\nu_{E_j}\cdot\nu_{2R})\,d\mu_j
       +|\nu_{2R}-e_n|^2\mu_j(D_{2R})\\
 &\le C\eta_j^2R^{n-1+2\beta}.
\end{align*}
The height estimate on $D_{2R}$ also gives
\[
 \sup_{\partial E_j\cap C_R}|x_n|
 \le\sup_{\partial E_j\cap D_{2R}}|x_n|
 \le C_\beta\eta_jR^{1+\beta}.
\]
{These two estimates prove \eqref{e086}.}
\end{proof}

\begingroup

{We next apply Proposition~\ref{graphrepl} to the sets in Lemma~\ref{badscale}
and study the limits of the normalized heights and the associated phase measures.}
For each $R\ge8$, we fix a cutoff
$\zeta_R\in C_c^\infty(B'_{8R})$ with
$0\le\zeta_R\le1$, $\zeta_R=1$ on $B'_{4R}$, and
$|\nabla\zeta_R|\le C/R$.
\begin{lemma}\label{heightlim}
Let $(E_j,\eta_j)$ be given by Lemma~\ref{badscale}.
We set $N_j=\eta_j^{-1/(2\beta)}$ and
\[
 u_j(x')=\int_{-N_j}^{N_j}
       [\chi_{E_j}(x',t)-\chi_H(x',t)]\,dt.
\]
After passing to a subsequence, there exists $v$ such that
\begin{enumerate}
\item[{(i)}] The normalized heights satisfy
\begin{equation}\label{e088}
 u_j/\eta_j\to v\quad\text{in }L^1_{\loc}(\R^{n-1}),
\end{equation}
and the limit satisfies
\begin{equation}\label{heightgrowth}
 |v(x')|\le C(1+|x'|)^{1+\beta}\quad\text{a.e.}
\end{equation}
\item[{(ii)}] For each fixed $R\ge8$, there are Lipschitz functions
$w_j^R$ with common compact support satisfying
\begin{equation}\label{e089}
 \|w_j^R\|_{H^1}\le C(R)\eta_j,\qquad \|w_j^R\|_\infty\le C\eta_jR^{1+\beta},
\end{equation}
with $\Lip(w_j^R)\to0$, and
\begin{equation}\label{heightstrong}
 w_j^R/\eta_j\to\zeta_Rv\quad\text{in }H^{1/2+s}(\R^{n-1}).
\end{equation}
\item[{(iii)}] {We have}
\begin{equation}\label{e090}
 \frac{v_{E_j}-v_H}{\eta_j}\,dx\rightharpoonup 2v(x')\,\HH^{n-1}\!\llcorner\{x_n=0\}
 \quad{\text{locally in }\R^n},
\end{equation}
{and}
\begin{equation}\label{phasetail}
 M\bigl((v_{E_j}-v_H)\chi_{D_R^c}\bigr)\le C\eta_jR^{\beta-2s}
\end{equation}
{for every $R\ge8$, where $M$ is defined in \eqref{weightedmass}.}
\end{enumerate}
\end{lemma}
\endgroup
\begin{proof}
\textit{(i)} By the definition of $N_j$, we have
\[
 \eta_jN_j^\beta=\eta_j^{1/2}\longrightarrow0.
\]
By \eqref{e085}, if $(x',r)\in E_j\triangle H$ and
$2(1+|x'|)\le|r|\le N_j$, then
\[
 1\le C\eta_j|r|^\beta\le C\eta_jN_j^\beta
 =C\eta_j^{1/2}\longrightarrow0.
\]
Thus the integrand defining $u_j$ vanishes in this range for all large $j$.
Combining the slab estimate \eqref{e085} with \eqref{e086} and
Lemmas~\ref{cutheight} and~\ref{bvheight}, we obtain
\[
 |u_j(x')|\le C\eta_j(1+|x'|)^{1+\beta},\qquad
 \mathcal A(\zeta_Ru_j)\le C(R)\eta_j^2.
\]
For $f_j=\zeta_Ru_j$, the total-variation estimate in the proof of
Lemma~\ref{truncate} gives
\[
 |Df_j|(\R^{n-1})\le C(R)(\eta_j+\eta_j^2).
\]
{These bounds give local $BV$ compactness of $u_j/\eta_j$, so
\eqref{e088} holds along a subsequence. Passing to a further subsequence
that converges almost everywhere, we obtain}
\[
 |v(x')|=\lim_{j\to\infty}\frac{|u_j(x')|}{\eta_j}
 \le C(1+|x'|)^{1+\beta}\quad\text{a.e.},
\]
which proves \eqref{heightgrowth}.

\medskip
\noindent\textit{(ii)} Applying Lemma~\ref{truncate} to $f_j$ with $\lambda=\eta_j^\kappa$ and
$\kappa=(1-2s)/4$, we obtain
\[
 \|w_j^R\|_{H^1}\le C(R)\eta_j,\qquad
 \|w_j^R\|_\infty\le C\eta_jR^{1+\beta},
\]
with $\Lip(w_j^R)\le C\eta_j^\kappa\to0$, and
\[
 \eta_j^{-1}\|w_j^R-f_j\|_1
 \le C(R)\eta_j^{2-2\kappa}\to0.
\]
{Since the supports lie in a fixed ball for each $R$ and $1/2+s<1$,
compact embedding and a diagonal argument over integer radii give
convergence along a common subsequence. By the preceding $L^1$ estimate
and part~(i), the limit is $\zeta_Rv$, so}
\[
 w_j^R/\eta_j\longrightarrow\zeta_Rv
 \quad\text{strongly in }H^{1/2+s}(\R^{n-1}).
\]

\medskip
\noindent\textit{(iii)} Let $\zeta\in C_c^1(D_L)$, with $L\ge1$.
By part~(i), for large $j$ and almost every $x'\in B'_L$, we have
$\int_{-L}^{L}(v_{E_j}-v_H)(x',t)\,dt=2u_j(x')$.
Moreover, \eqref{e085} allows us to choose $h_j=C(L)\eta_j<L$ such that
$|v_{E_j}-v_H|\le2\chi_{\{|x_n|\le h_j\}}$ on $C_L$.
Fubini's theorem and the mean value theorem give
\[
 \begin{aligned}
 &\left|\int\zeta\frac{v_{E_j}-v_H}{\eta_j}\,dx
       -2\int\zeta(x',0)\frac{u_j(x')}{\eta_j}\,dx'\right|\\
 &\quad=\frac1{\eta_j}\left|\int_{C_L}
       [\zeta(x',x_n)-\zeta(x',0)](v_{E_j}-v_H)\,dx\right|\\
 &\quad\le\frac{\|\partial_n\zeta\|_\infty}{\eta_j}
       \int_{C_L}|x_n|\,|v_{E_j}-v_H|\,dx\\
 &\quad\le\frac{2|B'_L|\|\partial_n\zeta\|_\infty}{\eta_j}h_j^2
       \le C(L,\zeta)\eta_j\longrightarrow0.
 \end{aligned}
\]
{Since part~(i) gives $u_j/\eta_j\to v$ in $L^1(B'_L)$ and
$\eta_j^{-1}\int_{C_L}|v_{E_j}-v_H|\,dx
\le4|B'_L|h_j/\eta_j\le C(L)$, approximation by smooth test functions yields}
\[
 \frac{v_{E_j}-v_H}{\eta_j}\,dx
 \rightharpoonup2v(x')\,\HH^{n-1}\!\llcorner\{x_n=0\}
 \quad\text{locally in }\R^n.
\]
To estimate the tail, set $A_k=D_{2^{k+1}R}\setminus D_{2^kR}$
and use \eqref{e085} to obtain
\[
 |(E_j\triangle H)\cap A_k|
 \le C(2^kR)^{n-1}\eta_j(2^kR)^{1+\beta}
 =C\eta_j(2^kR)^{n+\beta}.
\]
Since $|v_{E_j}-v_H|=2\chi_{E_j\triangle H}$ and $\beta<2s$, we have
\[
 \begin{aligned}
 \eta_j^{-1}M((v_{E_j}-v_H)\chi_{D_R^c})
 &\le \frac{2}{\eta_j}\sum_{k=0}^\infty
       (2^kR)^{-n-2s}|(E_j\triangle H)\cap A_k|\\
 &\le CR^{\beta-2s}\sum_{k=0}^\infty2^{k(\beta-2s)}
 \le C_{\beta,s}R^{\beta-2s}.
 \end{aligned}
\]
This proves \eqref{phasetail}.
\end{proof}

We next show that the limit in Lemma~\ref{heightlim} is fractional
harmonic and hence affine. Analogous conclusions were obtained in
\cite{ref8} for nonlocal minimal surfaces and in
\cite{ref20} for nonlocal phase transitions.
Here we derive the fractional harmonic equation for $v$ by passing to
the limit in the weak height equation, using the convergence in Lemma~\ref{heightlim}
and the error and tail estimates.
\par

\begin{lemma}\label{affine}
The function $v$ in Lemma~\ref{heightlim} satisfies
\begin{equation}\label{e092}
 (-\Delta)^{1/2+s}v=0\quad\text{in }\mathcal D'(\R^{n-1}).
\end{equation}
In particular there exist $b\in\R$, $\ell\in\R^{n-1}$ such that
\begin{equation*}
 v(x')=b+\ell\cdot x'.
\end{equation*}
\end{lemma}
\begin{proof}
Choose $R$ so that the $BV$ traces exist, fix
$\varphi\in C_c^\infty(B'_R)$, and set $\bar u_j=u_j\chi_{B'_R}$.
Let $h_j$ be the slab height in $C_R$, and let $b_j,T_j$ denote
the quantities defined in Section~\ref{graphsec} for $E_j$.
Lemma~\ref{heightlim} and the zero-extension formula
\eqref{bvzero} give
\[
 |D\bar u_j|(\R^{n-1})\le C(R)\eta_j,\qquad
 h_j\le C(R)\eta_j,\quad
 \int b_j\le C(R)\eta_j^2,\quad T_j\le C(R)\eta_j.
\]
{Dividing the identity in Proposition~\ref{heighteq} by $\eta_j$, we obtain}
\begin{align*}
 \left\langle L\frac{\bar u_j}{\eta_j},\varphi\right\rangle
 +\int\frac{F_j(x',u_j)}{\eta_j}\varphi\,dx'
 ={}&-\eta_j^{-1}\langle\mathscr H_{2s}\bar u_j-L\bar u_j,\varphi\rangle\\
 &-\eta_j^{-1}\mathcal R_j(\varphi)
   -\eta_j^{-1}\int q_j\varphi\,dx'.
\end{align*}
By Lemmas~\ref{linearize}--\ref{sliceerr} and \eqref{e065}, the absolute
value of the right-hand side is bounded by
\[
 C(R)\bigl(\eta_j^{1-2s}+\eta_j^{2-2s}
        +\eta_j^{-1}h_j^2T_j\textstyle\int b_j\bigr)
 \le C(R)\bigl(\eta_j^{1-2s}+\eta_j^{2-2s}+\eta_j^4\bigr)
 \longrightarrow0.
\]

{To pass to the limit on the left-hand side, we first consider the exterior field}
\[
 F_j(x)=2\int_{C_R^c}(\chi_H-\chi_{E_j})(y)|x-y|^{-n-2s}\,dy.
\]
{Since $\|F_j\|_{C^1}\le C(R)\eta_j$ on the inner test cylinder, we have}
\[
 \eta_j^{-1}|F_j(x',u_j)-F_j(x',0)|\le C(R)\eta_j\to0.
\]
{On $C_R^c\cap D_M$, the smoothness of the kernel allows us to apply \eqref{e090}.
For $M\ge2R$, \eqref{phasetail} also gives uniformly for $x$ in the fixed inner cylinder}
\[
 \sup_j\eta_j^{-1}\int_{D_M^c}
       \frac{|v_{E_j}-v_H|(y)}{|x-y|^{n+2s}}\,dy
 \le CM^{\beta-2s}\longrightarrow0.
\]
{Letting $j\to\infty$ and then $M\to\infty$, we therefore obtain}
\[
 \frac{F_j(x',0)}{\eta_j}
 \longrightarrow-2\int_{\R^{n-1}\setminus B'_R}
                 \frac{v(y')}{|x'-y'|^{n+2s}}\,dy'.
\]
{For the remaining term, we transfer $L$ to the test function and use
$u_j/\eta_j\to v$ in $L^1(B'_R)$ to obtain}
\begin{align*}
 \left\langle L\frac{\bar u_j}{\eta_j},\varphi\right\rangle
 &=\int_{B'_R}\frac{u_j(x')}{\eta_j}L\varphi(x')\,dx'\\
 &\longrightarrow\int_{B'_R}v(x')L\varphi(x')\,dx'
 =\langle L(v\chi_{B'_R}),\varphi\rangle,
\end{align*}
where
\[
 Lw(x')=2\operatorname{p.v.}\int
          \frac{w(x')-w(y')}{|x'-y'|^{n+2s}}\,dy'.
\]
By \eqref{heightgrowth} and $\beta<2s$, we have
\[
 \int_{\R^{n-1}\setminus B'_1}
       \frac{|v(y')|}{|y'|^{n+2s}}\,dy'
 \le C\int_1^\infty r^{\beta-2s-1}\,dr<\infty.
\]
{We split the integral defining $L$ into the parts inside and outside $B'_R$
and use the preceding limits to obtain}
\[
 \begin{aligned}
 \langle Lv,\varphi\rangle
 &=\langle L(v\chi_{B'_R}),\varphi\rangle
   -2\int_{B'_R}\varphi(x')\int_{\R^{n-1}\setminus B'_R}
       \frac{v(y')}{|x'-y'|^{n+2s}}\,dy'\,dx'\\
 &=\lim_{j\to\infty}\left[
       \left\langle L\frac{\bar u_j}{\eta_j},\varphi\right\rangle
       +\int\frac{F_j(x',u_j)}{\eta_j}\varphi\,dx'\right]=0.
 \end{aligned}
\]
Since $\varphi$ is arbitrary and $L$ is a positive constant multiple of
$(-\Delta)^{1/2+s}$, this proves
\[
 (-\Delta)^{1/2+s}v=0\quad\text{in }\mathcal D'(\R^{n-1}).
\]
{Interior regularity gives a smooth representative of $v$.
Since $0<\beta<2s$, the growth bound \eqref{heightgrowth} allows us to apply
the Liouville theorem \cite[Proposition~6.7]{ref8} with $\sigma=1/2+s$
and conclude that $v(x')=b+\ell\cdot x'$.}
\end{proof}

{We next use the height convergence in Lemma~\ref{heightlim} to compare
the localized energies. The graph replacement gives an error of
$o(\eta_j^2)$ on each fixed cylinder, and Proposition~\ref{e074}
controls the exterior error.}

\begin{lemma}\label{energylim}
{For the subsequence above and every fixed sufficiently large cutoff radius $R$, we have}
\begin{equation}\label{e095}
 \limsup_{j\to\infty}\left|
 \frac{\mathbf E_\psi(E_j)-\mathbf E_\psi(H)}{\eta_j^2}
 -Q_\psi(\zeta_Rv)\right|\le CR^{\beta-2s},
\end{equation}
where $C$ is independent of $R$.
\end{lemma}
\begin{proof}
We fix $R\ge8$ and use the functions $w_j^R$ from
Lemma~\ref{heightlim}. Since $\zeta_R=1$ on $B'_{4R}$, we may choose
$\rho\in(2R,3R)$ as in the proof of Proposition~\ref{graphrepl}, so that
\[
 G_j^R=(\mathcal S_{w_j^R}\cap C_\rho)\cup(E_j\setminus C_\rho)
\]
satisfies
\[
 |G_j^R\triangle E_j|\le C(R)\eta_j^{3-2\kappa},\qquad
 P_{2s}(G_j^R\triangle E_j,\R^n)\le C(R)\eta_j^{2+\gamma}.
\]
{Lemma~\ref{e068} therefore gives}
\begin{equation*}
 |\mathbf E_\psi(E_j)-\mathbf E_\psi(G_j^R)|=o_j(\eta_j^2)
\end{equation*}
{for fixed $R$. Moreover, for sufficiently large $j$ depending on $R$, we have}
\[
 \begin{aligned}
 M(v_{G_j^R}-v_H)
 &\le M(v_{E_j}-v_H)+2|G_j^R\triangle E_j|\\
 &\le C\eta_j+C(R)\eta_j^{3-2\kappa}\le C_0\eta_j,
 \end{aligned}
\]
where $C_0$ is independent of $R$.
The sets $G_j^R$ and $\mathcal S_{w_j^R}$ agree in $D_R$, and
\eqref{e085} and \eqref{e089} give their annular slab bounds with
constants independent of $R$. Proposition~\ref{e074} therefore gives
\[
 |\mathbf E_\psi(G_j^R)-\mathbf E_\psi(\mathcal S_{w_j^R})|
 \le C\eta_j^2R^{\beta-2s},
\]
with $C$ independent of $R$. Finally, \eqref{e089}--\eqref{heightstrong} and
Corollary~\ref{quadlimit} give
\[
 \frac{\mathbf E_\psi(\mathcal S_{w_j^R})-\mathbf E_\psi(H)}{\eta_j^2}
 \longrightarrow Q_\psi(\zeta_Rv).
\]
{Combining these three estimates by the triangle inequality, we obtain for fixed $R$}
\[
 \left|\frac{\mathbf E_\psi(E_j)-\mathbf E_\psi(H)}{\eta_j^2}
             -Q_\psi(\zeta_Rv)\right|
 \le CR^{\beta-2s}+o_j(1),
\]
{which yields \eqref{e095} as $j\to\infty$ and completes the proof.}
\end{proof}

{The graph of the affine limit bounds a half-space whose boundary need not
pass through the origin. The following lemma compares its localized energy
with that of $H$ using the radial symmetry of $\psi$.}

\begin{lemma}\label{halfenergy}
For every affine half-space $F\subset\R^n$,
$\mathbf E_\psi(F)\le\mathbf E_\psi(H)$.
\end{lemma}
\begin{proof}
{Since rotations in the $x$ variables preserve $\psi$ and $z^a$,
we may assume that $F=\{x_n<d\}$ and integrate the Poisson kernel in $x'$ to obtain}
\[
 v_F^e(x,z)=-c_s\int_0^{(x_n-d)/z}(1+t^2)^{-s-1/2}\,dt,
 \qquad c_s=2\sigma_{1,s}.
\]
{The extension is independent of $x'$, so differentiating and using $a=1-2s$ gives}
\[
 z^a|\nabla v_F^e|^2
 =c_s^2z^{2s-1}\bigl((x_n-d)^2+z^2\bigr)^{-2s}.
\]
For fixed $z>0$, we set
\[
 A_z(r)=\int_{\R^{n-1}}\psi(x',r,z)\,dx',\qquad
 k_z(r)=(r^2+z^2)^{-2s},\qquad
 I_z(d)=\int_\R A_z(r)k_z(r-d)\,dr.
\]
Both $A_z$ and $k_z$ are nonnegative, even and nonincreasing in $|r|$.
Since the symmetric decreasing rearrangement of $k_z(\cdot-d)$ is $k_z$,
the Hardy--Littlewood inequality \cite[Lemma~1.6]{refburch} gives
\[
 I_z(d)\le\int_\R A_z(r)k_z(r)\,dr=I_z(0).
\]
Tonelli's theorem then yields
\[
 \mathbf E_\psi(F)
 =\frac{d_sc_s^2}{2}\int_0^\infty z^{2s-1}I_z(d)\,dz
 \le\frac{d_sc_s^2}{2}\int_0^\infty z^{2s-1}I_z(0)\,dz
 =\mathbf E_\psi(H).\qedhere
\]
\end{proof}

\par\medskip
We now combine the preceding energy estimates to prove Theorem~\ref{decay}.

\begin{proof}[Proof of Theorem~\ref{decay}]
We argue by contradiction and assume that $\varepsilon(r)/r^{2\beta}$
is unbounded. By Lemmas~\ref{badscale}--\ref{energylim}, there exist
$E_j$, $\eta_j\downarrow0$ and $v(x')=b+\ell\cdot x'$ such that
\begin{gather*}
 \Th_{E_j}(0,1)-1\ge\tfrac12\eta_j^2,\\
 \limsup_j\left|
 \frac{\mathbf E_\psi(E_j)-\mathbf E_\psi(H)}{\eta_j^2}
       -Q_\psi(\zeta_Rv)\right|\le CR^{\beta-2s}.
\end{gather*}
The constant in the second line is independent of $R$.

{Since $\zeta_R=1$ on $B'_{4R}$, the affine half-space $\mathcal S_{tv}$
agrees with $\mathcal S_{t\zeta_Rv}$ in $D_R$ for every $t>0$.}
The bounds $|v(x')|\le C(1+|x'|)$ and $0\le\zeta_R\le1$ imply
\[
 M(v_{\mathcal S_{tv}}-v_H)+M(v_{\mathcal S_{t\zeta_Rv}}-v_H)
 \le Ct\int_{\R^{n-1}}
         (1+|x'|)^{1-n-2s}\,dx'\le Ct.
\]
For $F\in\{\mathcal S_{tv},\mathcal S_{t\zeta_Rv}\}$ and $\rho\ge R$,
we also have
\[
 (F\triangle H)\cap(D_{2\rho}\setminus D_\rho)
 \subset\{|x_n|\le Ct\rho\}
 \subset\{|x_n|\le Ct\rho^{1+\beta}\}.
\]
{Since the constants in these bounds are independent of $R$,
Proposition~\ref{e074} and Lemma~\ref{halfenergy} give}
\begin{align*}
 \mathbf E_\psi(\mathcal S_{t\zeta_Rv})-\mathbf E_\psi(H)
 &\le\mathbf E_\psi(\mathcal S_{tv})-\mathbf E_\psi(H)
       +Ct^2R^{\beta-2s}\\
 &\le Ct^2R^{\beta-2s}.
\end{align*}
{For fixed $R$, Proposition~\ref{expansion} and the preceding bound give}
\[
 Q_\psi(\zeta_Rv)
 =\lim_{t\downarrow0}
 \frac{\mathbf E_\psi(\mathcal S_{t\zeta_Rv})-\mathbf E_\psi(H)}{t^2}
 \le CR^{\beta-2s}.
\]
{Combining this bound with the energy estimate above and using $\beta<2s$, we obtain}
\begin{equation}\label{e098}
 \limsup_j\frac{\mathbf E_\psi(E_j)-\mathbf E_\psi(H)}{\eta_j^2}
 \le\lim_{R\to\infty}CR^{\beta-2s}=0.
\end{equation}
For the lower bound, monotonicity and \eqref{e084} give
$\Th_{E_j}(0,r)-1\ge\Th_{E_j}(0,1)-1\ge\eta_j^2/2$
for $1\le r\le2$, so integration in the radial variable yields
\begin{align*}
 \mathbf E_\psi(E_j)-\mathbf E_\psi(H)
 &=\theta_{n,s}\int_1^2[-\psi'(r)]r^{n-2s}
                [\Th_{E_j}(0,r)-1]\,dr\\
 &\ge\frac{\theta_{n,s}\eta_j^2}{2}
          \int_1^2[-\psi'(r)]r^{n-2s}\,dr
 =c_\psi\eta_j^2,
\end{align*}
{where $c_\psi>0$. This contradicts \eqref{e098} and proves that
$\varepsilon(r)\le C_\beta r^{2\beta}$ for small $r$.}

For $K\Subset\Omega_0$, we set $d_K=\inf_Kd>0$ and substitute
$r=\rho/d(q)$ into the preceding estimate to obtain, for all sufficiently
small $\rho>0$ and every $q\in\partial E\cap K$,
\[
 \Th_E(q,\rho)-1
 \le\varepsilon\!\left(\frac{\rho}{d(q)}\right)
 \le C_\beta\left(\frac{\rho}{d(q)}\right)^{2\beta}
 \le C_\beta d_K^{-2\beta}\rho^{2\beta}.
\]
Multiplying by $\theta_{n,s}$ gives \eqref{e016}, which proves (i).

{To prove (ii) and (iii), we apply this density estimate on a larger
compact neighborhood $K_1$ of $K$ and obtain for small $r$}
\[
 \sup_{y\in\partial E\cap D_{Ar}(q)}[\Th_E(y,Ar)-1]
 \le C_{K_1,\beta}(Ar)^{2\beta}.
\]
{Theorem~\ref{heighttilt} then gives a unit normal vector $\nu_{q,r}$ such that}
\begin{align*}
 &r^{1-n}\int_{\partial^*E\cap D_r(q)}
       (1-\nu_E\cdot\nu_{q,r})\,d\HH^{n-1}\\
 &\hspace{8mm}+r^{-2}\sup_{y\in\partial E\cap D_r(q)}
                 |(y-q)\cdot\nu_{q,r}|^2
 \le C_{K,\beta}r^{2\beta}.
\end{align*}
{The height and integral terms give \eqref{e017} and \eqref{e018}, respectively,
with the same unit normal vector $\nu_{q,r}$, completing the proof.}\qedhere

\end{proof}

\section{Regularity and improvement of flatness}\label{regsec}
In this section, we use Theorem~\ref{decay} to prove regularity and
improvement of flatness. We first prove local smoothness under the
half-space density condition. We then establish a density gap for
stationary cones and show that a density bound at one fixed radius
implies local smoothness. Finally, we prove and iterate improvement of flatness
to obtain the estimates and uniqueness of the tangent half-space in
Theorem~\ref{main}.

\subsection{Regularity under the density condition.}\label{densreg}
Under the half-space density condition, we first use the estimates of
Theorem~\ref{decay} to obtain a local $C^{1,\beta}$ graph in
Lemma~\ref{c1graph}. The nonlocal mean curvature equation then gives
the $C^\infty$ regularity stated below.

\begin{theorem}\label{densone}
Let $E$ be stationary in $\Omega$ and have locally finite fractional
perimeter. If
\[
 \Theta_E(q)=\theta_{n,s}
\]
for every $q\in\partial E\cap\Omega$, then $\partial E\cap\Omega$ is a locally embedded $C^\infty$ hypersurface.
\end{theorem}

To prove Theorem~\ref{densone}, we first compare the unit normal vectors
$\nu_{q,r}$ of the approximating planes in Theorem~\ref{decay} at radii
$r$ and $r/2$. The tilt estimate shows that these vectors converge as
$r\downarrow0$. Together with the height estimate, this gives the local
graph representation in the following lemma.

\begin{lemma}\label{c1graph}
Under the assumptions of Theorem~\ref{densone}, the boundary is locally a
$C^{1,\beta}$ graph for every $0<\beta<2s$.
\end{lemma}
\begin{proof}
We fix a compact neighborhood $K\Subset\Omega$ of $p\in\partial E$.
For $q\in\partial E\cap K$ and small $r>0$, we argue as in the proof of
Lemma~\ref{badscale} and use the tilt estimate \eqref{e018} and the lower
area bound \eqref{e029} to obtain
\begin{align*}
 |\nu_{q,r}-\nu_{q,r/2}|^2
 &\le\frac{2}{\mu(D_{r/2}(q))}
     \int_{D_{r/2}(q)}
     \bigl(|\nu_{q,r}-\nu_E|^2+|\nu_E-\nu_{q,r/2}|^2\bigr)\,d\mu\\
 &\le Cr^{1-n}r^{n-1+2\beta}=Cr^{2\beta}.
\end{align*}
Thus $|\nu_{q,r}-\nu_{q,r/2}|\le Cr^\beta$, and
\[
 \sum_{j=0}^{\infty}
 |\nu_{q,2^{-j}r}-\nu_{q,2^{-j-1}r}|
 \le Cr^\beta\sum_{j=0}^{\infty}2^{-j\beta}<\infty.
\]
It follows that $\nu_{q,2^{-j}r}$ converges to a unit normal vector
$\nu(q)$, with~\mbox{$|\nu(q)-\nu_{q,r}|\le C_\beta r^\beta$}.
Moreover, the same comparison gives
\[
 \sup_{r/2\le t\le r}|\nu_{q,t}-\nu_{q,r}|\le Cr^\beta,
\]
so $\lim_{r\downarrow0}\nu_{q,r}=\nu(q)$.
For $d=|q-q'|>0$ and $r=4d$, the inclusion
$D_{r/2}(q)\subset D_r(q)\cap D_r(q')$ allows us to make the same
comparison on $D_{r/2}(q)$, giving
\[
 \mu(D_{r/2}(q))|\nu_{q,r}-\nu_{q',r}|^2
 \le Cr^{n-1+2\beta}.
\]
Using the lower area bound, we obtain
\[
 |\nu_{q,r}-\nu_{q',r}|\le Cr^\beta.
\]
Consequently,
\begin{align*}
 |\nu(q)-\nu(q')|
 &\le |\nu(q)-\nu_{q,r}|+|\nu_{q,r}-\nu_{q',r}|
             +|\nu_{q',r}-\nu(q')|\\
 &\le Cr^\beta\le C|q-q'|^\beta.
\end{align*}
The height estimate \eqref{e017} at center $q$ and radius $2d$ also gives
\begin{equation}\label{e100}
 \begin{aligned}
 |(q'-q)\cdot\nu(q)|
 &\le |(q'-q)\cdot\nu_{q,2d}|
          +d|\nu_{q,2d}-\nu(q)|\\
 &\le C|q-q'|^{1+\beta}.
 \end{aligned}
\end{equation}

After rotating so that $\nu(p)=e_n$, we shrink the neighborhood until
$|\nu(q)-e_n|<1/4$, so $\nu_n(q)>3/4$.
If two boundary points $q,q'$ lie on the same vertical line, then
$q'-q=te_n$ and \eqref{e100} gives
\[
 \tfrac34|t|\le |(q'-q)\cdot\nu(q)|\le C|t|^{1+\beta}.
\]
For $|t|$ sufficiently small, this forces $t=0$, so each vertical line
meets the boundary at most once in this neighborhood.
The phase separation in Lemma~\ref{unifflat}(ii) also ensures that each
vertical line over a smaller base disk meets the boundary, so
$\partial E=\{(x',u(x'))\}$ in the smaller cylinder.
Writing $\nu'=(\nu_1,\ldots,\nu_{n-1})$ and applying \eqref{e100} to
$q=(x',u(x'))$ and $q'=(y',u(y'))$, we obtain
\[
 |\nu'(q)\cdot(y'-x')+\nu_n(q)(u(y')-u(x'))|
 \le C|q'-q|^{1+\beta}.
\]
We shrink the cylinder so that its diameter $\delta$ satisfies
$C\delta^\beta\le1/4$ and use $\nu_n(q)>3/4$ and $|\nu'(q)|<1/4$ to obtain
\[
 \begin{aligned}
 \tfrac34|u(y')-u(x')|
 &\le\tfrac14|y'-x'|\\
 &\quad+C\delta^\beta\bigl(|y'-x'|+|u(y')-u(x')|\bigr).
 \end{aligned}
\]
Thus $|u(y')-u(x')|\le |y'-x'|$, and using this bound in
\eqref{e100} gives
\[
 \left|u(y')-u(x')+
 \frac{\nu'(x',u(x'))}{\nu_n(x',u(x'))}\cdot(y'-x')\right|
 \le C|y'-x'|^{1+\beta}.
\]
It follows that
\[
 \nabla u(x')=-\frac{\nu'(x',u(x'))}{\nu_n(x',u(x'))}
\]
and
\[
 |\nabla u(y')-\nabla u(x')|
 \le C|\nu(y',u(y'))-\nu(x',u(x'))|
 \le C|y'-x'|^\beta.
\]
Thus $u\in C^{1,\beta}$, which proves the lemma.
\end{proof}

We next pass from the weak equation to the viscosity formulation
of \cite[Definition~4.2]{ref16} for a local Lipschitz graph.
To do this, we verify the curvature inequalities for smooth graphs
touching from above or below.

\begin{lemma}\label{viscosity}
A locally Lipschitz boundary satisfying \eqref{e002} solves
the nonlocal mean curvature equation in the viscosity sense.
\end{lemma}
\begin{proof}
We extend the local Lipschitz height $u$ to a bounded Lipschitz function.
The exterior data then define a smooth field $F$ in a smaller cylinder.
Since each vertical slice has $N=1$, we have
$b=0$, $\mathcal R=0$ and $q=0$, and Proposition~\ref{heighteq} gives
\[
 \langle\mathscr H_{2s}u,\varphi\rangle=\int f(x')\varphi(x')\,dx',
\]
where $f(x')=-F(x',u(x'))$.
To compare $u$ with another function, let $B'$ be a ball compactly
contained in the domain of the weak equation and take a bounded Lipschitz
function $v$ such that $v\ge u$ outside some compact set $K\Subset B'$.
Setting $w=(u-v)^+$, we write
\[
 A=\frac{u(x')-u(y')}{|x'-y'|},\qquad
 B=\frac{v(x')-v(y')}{|x'-y'|}.
\]
Since
\[
 G_{2s}(q)=\int_0^q(1+\tau^2)^{-(n+2s)/2}\,d\tau,
 \qquad G_{2s}'(q)=(1+q^2)^{-(n+2s)/2}>0,
\]
and $r\mapsto r^+=\max\{r,0\}$ is nondecreasing, we have
\[
 [G_{2s}(A)-G_{2s}(B)](w(x')-w(y'))\ge0.
\]
Smooth approximation allows us to use $w$ as a test function
in \eqref{e054}, which gives
\[
 \begin{aligned}
 \langle\mathscr H_{2s}u-\mathscr H_{2s}v,w\rangle
 &=\iint_{\R^{n-1}\times\R^{n-1}}
 \frac{[G_{2s}(A)-G_{2s}(B)](w(x')-w(y'))}
 {|x'-y'|^{n-1+2s}}\,dx'\,dy'\\
 &\ge0.
 \end{aligned}
\]

To prove the viscosity subsolution inequality, fix
$B'_\rho(x'_0)\Subset B'$ and suppose that
$\varphi\in C^2(\overline{B'_\rho(x'_0)})$ satisfies
\[
 \varphi(x'_0)=u(x'_0),\qquad \varphi\ge u\text{ in }B'_\rho(x'_0),
 \qquad \mathscr H_{2s}\widehat\varphi(x'_0)>f(x'_0),
\]
where $\widehat\varphi=\varphi$ in $B'_\rho(x'_0)$ and
$\widehat\varphi=u$ outside this ball. We set
$\varphi_\delta=\varphi+\delta|x'-x'_0|^2$ and let
$\widehat v_0=\varphi_\delta$ in $B'_\rho(x'_0)$ and
$\widehat v_0=u$ outside. We then interpolate between $\varphi_\delta$ and $u$
in the annulus $\mathcal A=B'_\rho(x'_0)\setminus B'_{\rho-h}(x'_0)$,
where $0<h<\rho/4$, to obtain a bounded Lipschitz function $v_0\ge u$
with $v_0=\widehat v_0$ outside $\mathcal A$.
For $r<\rho/2$, the separation
$\operatorname{dist}(B'_r(x'_0),\mathcal A)\ge\rho/4$
and the bound $|G_{2s}'|\le1$ give
\[
 |\mathscr H_{2s}v_0(x')-\mathscr H_{2s}\widehat v_0(x')|
 \le 2\int_{\mathcal A}
 \frac{|v_0(y')-\widehat v_0(y')|}{|x'-y'|^{n+2s}}\,dy'
 \le C_\rho|\mathcal A|\,\|v_0-\widehat v_0\|_\infty.
\]
By continuity, we can choose $\delta$, $h$ and $r$ sufficiently small
and $c>0$ such that $v_0(x'_0)=u(x'_0)$,
\[
 v_0>u\quad\text{in }B'_r(x'_0)\setminus\{x'_0\},
\]
and
\[
 \mathscr H_{2s}v_0-f\ge c\quad\text{in }B'_r(x'_0).
\]
We take $0\le\zeta\in C_c^\infty(B'_{r/2}(x'_0))$ with $\zeta=1$
near $x'_0$, and set
\[
 v_\varepsilon=v_0-\varepsilon\zeta,\qquad
 A_\varepsilon=\{u>v_\varepsilon\},\qquad
 w_\varepsilon=(u-v_\varepsilon)^+.
\]
For sufficiently small $\varepsilon>0$, we have
$x'_0\in A_\varepsilon\Subset B'_r(x'_0)$,
\[
 \mathscr H_{2s}v_\varepsilon-f\ge c/2\quad\text{on }A_\varepsilon,
\]
and $\int_{A_\varepsilon}w_\varepsilon\,dx'>0$.
Testing the weak equation with $w_\varepsilon$ and using the comparison
inequality above, we obtain
\[
 \begin{aligned}
 0&\le
 \langle\mathscr H_{2s}u-\mathscr H_{2s}v_\varepsilon,
                w_\varepsilon\rangle\\
 &=\int_{A_\varepsilon}
       (f-\mathscr H_{2s}v_\varepsilon)w_\varepsilon\,dx'
 \le-\frac c2\int_{A_\varepsilon}w_\varepsilon\,dx'<0.
 \end{aligned}
\]
This contradiction proves the viscosity subsolution inequality
$\mathscr H_{2s}\widehat\varphi(x'_0)\le f(x'_0)$ for tests from above.
For tests from below, the same argument with $(v_\varepsilon-u)^+$
yields $\mathscr H_{2s}\widehat\varphi(x'_0)\ge f(x'_0)$.
Hence $u$ is a viscosity solution of $\mathscr H_{2s}u=f$,
which is the nonlocal mean curvature equation for $E$.
\end{proof}

\par\medskip
We now prove Theorem~\ref{densone}.
\begin{proof}[Proof of Theorem~\ref{densone}]
For $s<\beta<2s$, Lemmas~\ref{c1graph}--\ref{viscosity} give a local
$C^{1,\beta}$ graph satisfying the viscosity equation with a
smooth exterior field. After rotating coordinates and restricting to a
smaller ball, we have $\|\nabla u\|_\infty\le M$ with $M$ small, and
for $|q|\le M$ we obtain
\[
 (1+M^2)^{-(n+2s)/2}\le
 G_{2s}'(q)=(1+q^2)^{-(n+2s)/2}\le1.
\]
This bound gives uniform ellipticity. Since $\beta>s$, we can repeatedly
apply the regularity estimates in \cite[Sections~3.3--3.4]{ref2} with
fractional parameter $2s$ to obtain $u\in C^k_{\loc}$ for every integer
$k\ge1$, and hence $u\in C^\infty_{\loc}$.
\end{proof}

\subsection{Density gap and a regularity criterion.}\label{gapcrit}
\leavevmode{In Theorem~\ref{conegap}, we show that the density of every nonflat
stationary cone exceeds the half-space density by a uniform gap
depending on $n$ and $s$, analogous to that established for minimizing
cones in \cite{ref8}.} We then use this gap in Theorem~\ref{criterion}
to obtain regularity from a density bound at one point and one radius.

\begin{theorem}\label{conegap}
There exists $\delta_{n,s}>0$ such that every nontrivial stationary cone
$C\subset\R^n$ with nonflat boundary satisfies
\[
 \Theta_C(0)\ge(1+\delta_{n,s})\theta_{n,s}.
\]
\end{theorem}

The following lemma describes stationarity and normalized density
under products with $\R$, as needed for dimension reduction.
\par
\begin{lemma}\label{product}
Let $D\subset\R^{n-1}$ have locally finite fractional perimeter,
and let $C=D\times\R$. For every open set $U\subset\R^{n-1}$,
\[
 C\text{ is stationary in }U\times\R
 \quad\Longleftrightarrow\quad
 D\text{ is stationary in }U.
\]
If $D$ is a cone, then
\begin{equation}\label{e105}
 \Th_C(0)=\Th_D(0).
\end{equation}
\end{lemma}
\begin{proof}

The analogous product property for minimizers is proved in
\cite[Theorem~10.1]{ref8}, and here we use the first variation.
Integrating the first variation in the last coordinate reduces it
to the first variation for $D$, since
\[
 \int_{\R}\frac{dt}{(|x'-y'|^2+t^2)^{(n+2s)/2}}
 =\frac{c_{n,s}}{|x'-y'|^{n-1+2s}},
\]
where $c_{n,s}>0$. Thus stationarity is equivalent in the two dimensions.
For the density identity, we use $v_C^e(x',x_n,z)=v_D^e(x',z)$,
homogeneity and Fubini's theorem to obtain
\[
 \int_{B_1^+\subset\R^{n+1}}z^a|\nabla v_C^e|^2
 =\left(\int_{-1}^1(1-\tau^2)^{(n-1-2s)/2}\,d\tau\right)
 \int_{B_1^+\subset\R^n}z^a|\nabla v_D^e|^2.
\]
The same factor appears in the half-space energies and cancels after normalization,
which proves Lemma~\ref{product}.
\end{proof}

The next lemma reduces the dimension by taking a tangent cone at a
nonzero boundary point.
\par

\begin{lemma}\label{splitcone}
Let $C\subset\R^n$ be a nontrivial stationary cone and
$q\in\partial C\setminus\{0\}$. Let $C_0$ be any limit of
$(C-q)/r_j$ in $L^1_{\loc}$ along a sequence $r_j\downarrow0$.
Then, up to a rotation, $C_0=D\times\R$, where $D\subset\R^{n-1}$
is a nontrivial stationary cone. Moreover,
\begin{equation}\label{e107}
 \Th_D(0)=\Th_C(q)\le\Th_C(0).
\end{equation}
\end{lemma}
\begin{proof}

The splitting argument in the proof of Lemma~6.22 in \cite{ref26}
gives $C_0=D\times\R$ after a rotation. Proposition~\ref{tancones}
and Lemma~\ref{product} then give stationarity of $D$ and
$\Th_D(0)=\Th_C(q)$. Moreover, $\Th_C(q)\le\Th_C(0)$ by
\cite[Lemma~6.18]{ref26}, which completes the proof of \eqref{e107}.
\end{proof}

{The dimension reduction argument also requires a result for cones
that are smooth away from the origin. The following lemma from
Theorem~1.1 of \cite{ref22} and the subsequent discussion there shows that such a cone
is a half-space if its boundary is a globally Lipschitz graph with zero
nonlocal mean curvature.}

\begin{lemma}[{\cite{ref22}}]\label{graphcone}
Let $u$ be globally Lipschitz with
$u\in C^\infty(\R^{n-1}\setminus\{0\})$, and set $E=\mathcal S_u$.
Assume that $H_{2s}[E](x)=0$ for every $x\in\partial E\setminus\{0\}$
and that, for every $t>0$ and $x'\in\R^{n-1}$,
\[
 u(tx')=tu(x').
\]
Then $u(x')=\ell\cdot x'$ for some $\ell\in\R^{n-1}$,
so $E$ is a half-space.
\end{lemma}

We next apply Lemma~\ref{graphcone} to a sequence of cones converging
to a half-space, assuming their boundaries are smooth away from the origin. For large $j$, improvement of
flatness gives local graphs on a fixed annulus. Homogeneity extends
these to global graphs, so Lemma~\ref{graphcone} applies.

\begin{lemma}\label{isolation}
Let $C_j\subset\R^n$ be stationary cones with smooth boundaries away from
$0$, and let $H$ be a half-space. If
\[
 \begin{aligned}
 \chi_{C_j}&\longrightarrow\chi_H &&\text{in }L^1_{\loc}(\R^n),\\
 \partial C_j&\longrightarrow\partial H &&\text{locally in Hausdorff distance},
 \end{aligned}
\]
then $C_j$ is a half-space for all sufficiently large $j$.
\end{lemma}
\begin{proof}
After rotating so that $H=\{x_n<0\}$, we use convergence and
homogeneity to obtain
\[
 \{x_n<-\epsilon_j|x'|\}\subset C_j
 \subset\{x_n\le\epsilon_j|x'|\},
\]
where $\epsilon_j\to0$. Since $C_j$ is stationary and its boundary
is smooth away from the origin, the first variation formula gives
$H_{2s}[C_j](x)=0$ for every $x\in\partial C_j\setminus\{0\}$.
This equation also holds in the viscosity sense, see \cite{ref5}.

We cover $\{(x',0):1/2\le|x'|\le2\}$ by finitely many fixed balls
whose closures avoid the origin. For large $j$, the inclusions above
allow us to apply the local graph regularity result in
\cite{ref27} with the Euclidean metric
and fractional parameter $2s$. This gives a graph in the
$x_n$-direction on each smaller ball with uniform $C^{1,\gamma}$ bounds
for $0<\gamma<2s$. Since the local graph functions agree on overlaps, we can combine them
into a single function $u_j$ on $1/2<|x'|<2$.

By homogeneity, we extend $u_j$ by $u_j(x')=|x'|u_j(x'/|x'|)$ for
$x'\ne0$ and set $u_j(0)=0$. This gives $C_j=\mathcal S_{u_j}$ and
\[
 |u_j(x')|\le\epsilon_j|x'|,\qquad
 \sup_{x'\ne0}|\nabla u_j(x')|\le C.
\]
Thus $u_j$ is globally Lipschitz and smooth away from the origin,
so Lemma~\ref{graphcone} shows that $u_j$ is linear.
Since $C_j=\mathcal S_{u_j}$, each $C_j$ is therefore a half-space
once $j$ is sufficiently large.
\end{proof}

\par\medskip
We now combine the preceding lemmas to prove Theorem~\ref{conegap}.
\begin{proof}[Proof of Theorem~\ref{conegap}]
We argue by induction on the dimension. When $n=1$, every nontrivial
cone is a half-line, so we may take $\delta_{1,s}=1$.
If the result holds in dimension $n-1$ but fails in dimension $n$,
there exist nonflat stationary cones $C_j$ such that
\[
 1<\Th_{C_j}(0)<1+1/j.
\]
After passing to a subsequence, Propositions~\ref{extcompact},
\ref{tancones} and Corollary~\ref{bdyconv} give
\[
 \begin{aligned}
 \chi_{C_j}&\to\chi_H &&\text{in }L^1_{\loc}(\R^n),\\
 \partial C_j&\to\partial H &&\text{locally in Hausdorff distance},
 \end{aligned}
\]
where $H$ is a half-space. For large $j$ and every
$q\in\partial C_j\setminus\{0\}$, Lemma~\ref{splitcone} gives
a tangent cone $D\times\R$ to $C_j$ at $q$ satisfying
\[
 \Th_D(0)=\Th_{C_j}(q)\le\Th_{C_j}(0)<1+\delta_{n-1,s}.
\]
By the induction hypothesis, $D$ is a half-space, so for every
$q\in\partial C_j\setminus\{0\}$,
\[
 \Theta_{C_j}(q)=\theta_{n,s}.
\]
Theorem~\ref{densone} therefore gives smoothness of $\partial C_j$
away from the origin. Lemma~\ref{isolation} then implies that $C_j$ is
a half-space for large $j$, contradicting the choice of the sequence
and proving the theorem.
\end{proof}

We now use the density gap to obtain regularity from a density bound
at one center and one radius. Monotonicity bounds the limiting densities
at nearby points, and the gap forces them to equal the half-space value.

\begin{theorem}\label{criterion}
There exist $\varepsilon_*=\varepsilon_*(n,s)>0$ and
$\kappa_*=\kappa_*(n,s)\in(0,1/4)$ with the following property.
Let $R>0$, let $p\in\partial E$, and assume that $E$ has locally finite
fractional perimeter and is stationary in $D_{2R}(p)$. If
\begin{equation}\label{e011}
 \Theta_E(p,R)\le(1+\varepsilon_*)\theta_{n,s},
\end{equation}
then $\partial E\cap D_{\kappa_*R}(p)$ is a locally embedded
$C^\infty$ hypersurface.
\end{theorem}

\begin{proof}
Set $\delta=\delta_{n,s}$ and $\varepsilon_*=\delta/4$, and choose
$0<\kappa_*<1/4$ sufficiently small that
\[
 (1-\kappa_*)^{-(n-2s)}(1+\varepsilon_*)<1+\delta.
\]
For $q\in\partial E\cap D_{\kappa_*R}(p)$ and $r=(1-\kappa_*)R$,
the inclusion $B_r^+(q)\subset B_R^+(p)$ and monotonicity give
\[
 \Theta_E(q)\le\Theta_E(q,r)
 \le(1-\kappa_*)^{-(n-2s)}\Theta_E(p,R)
 <(1+\delta)\theta_{n,s}.
\]
Proposition~\ref{tancones} and the density gap in
Theorem~\ref{conegap} therefore imply that every tangent cone at
$q$ is a half-space.
Since $q$ was arbitrary, $\Theta_E(q)=\theta_{n,s}$ throughout
$\partial E\cap D_{\kappa_*R}(p)$. Theorem~\ref{densone} now shows that
this boundary is a $C^\infty$ hypersurface.
\end{proof}

Combining this criterion with the density gap, we obtain the following
characterization of regular points and a uniform lower bound for the
density at all other points.

\begin{corollary}\label{regularset}
Let $E$ be stationary in $\Omega$ and have locally finite fractional
perimeter. For $p\in\partial E\cap\Omega$,
\[
 \begin{aligned}
 p\text{ is regular}
 &\quad\Longleftrightarrow\quad \Theta_E(p)=\theta_{n,s}\\
 &\quad\Longleftrightarrow\quad
 \partial E\text{ is a smooth embedded graph near }p.
 \end{aligned}
\]
Moreover,
\[
 \Theta_E(p)\ne\theta_{n,s}
 \quad\Longrightarrow\quad
 \Theta_E(p)\ge(1+\delta_{n,s})\theta_{n,s}.
\]
The set $\{p\in\partial E\cap\Omega:\Theta_E(p)=\theta_{n,s}\}$ is
relatively open in $\partial E\cap\Omega$.
\end{corollary}
\begin{proof}
By Proposition~\ref{tancones}, $p$ is regular if and only if
$\Theta_E(p)=\theta_{n,s}$. In this case, \eqref{e011} holds at small radii, so
Theorem~\ref{criterion} gives a smooth graph. Conversely, blow-up
at a smooth point gives a tangent half-space, so
Proposition~\ref{tancones} gives density $\theta_{n,s}$.
At all other points, applying Theorem~\ref{conegap} to a tangent
cone gives the stated density gap.
\end{proof}

Applying Theorem~\ref{decay} near a regular point now gives decay of
the density excess, height and tilt.

\begin{corollary}\label{old54}
Let $p$ be as in Theorem~\ref{main}. There is an open set
$O\Subset\Omega$ containing $p$ such that the estimates
\eqref{e016}--\eqref{e018} hold for every $K\Subset O$ and every
$\beta\in(0,2s)$.
\end{corollary}
\begin{proof}
Since Proposition~\ref{tancones} gives $\Theta_E(p)=\theta_{n,s}$,
Corollary~\ref{regularset} allows us to choose an open set $O\Subset\Omega$
containing $p$ such that $\Theta_E(q)=\theta_{n,s}$ for every
$q\in\partial E\cap O$. Applying Theorem~\ref{decay} in $O$ gives
\eqref{e016}--\eqref{e018}.
\end{proof}

\subsection{Improvement of flatness.}\label{flatsec}\label{flatstep}\label{flatiter}
We complete the proof of Theorem~\ref{main} by improving flatness
at one scale and then iterating.

Throughout this subsection, set inclusions are understood up to sets of measure zero.
We say that $E$ is trapped with height $h$ and oriented unit normal vector $\nu$
in $D_r(p)$ if
\[
 D_r(p)\cap\{(x-p)\cdot\nu<-h\}\subset E,\qquad
 D_r(p)\cap\{(x-p)\cdot\nu>h\}\subset E^c.
\]
Then $\partial E\cap D_r(p)\subset\{|(x-p)\cdot\nu|\le h\}$.
\begingroup

The next theorem improves the height bound from $D_1$ to $D_{1/2}$,
allowing the plane to rotate by an amount proportional to the height.
The assumptions on larger balls control the nonlocal tail, as in
\cite{ref8}.

\begin{theorem}\label{flatness}
Let $\alpha\in(0,2s)$ and let $\varepsilon_*$ be as in
Theorem~\ref{criterion}. There exists $k_0=k_0(n,s,\alpha)$ such that
the following holds for every integer $k\ge k_0$ and $\eta=2^{-k\alpha}$.
Let $E$ be stationary in $D_{2^{k+1}}$, have locally finite fractional
perimeter, and satisfy
\[
 0\in\partial E,\qquad \Theta_E(0,2^k)\le(1+\varepsilon_*)\theta_{n,s}.
\]
Assume that, for $\ell=0,\ldots,k$, there is $\nu_\ell\in\mathbb S^{n-1}$
such that
\[
 \{x\cdot\nu_\ell<-\eta2^{\ell(1+\alpha)}\}
 \subset E\subset\{x\cdot\nu_\ell\le\eta2^{\ell(1+\alpha)}\}
 \quad\text{in }D_{2^\ell}.
\]
Then there exists $\nu_{-1}\in\mathbb S^{n-1}$ with
$|\nu_{-1}-\nu_0|\le C(n,s,\alpha)\eta$ such that
\[
 \{x\cdot\nu_{-1}<-\eta2^{-1-\alpha}\}
 \subset E\subset\{x\cdot\nu_{-1}\le\eta2^{-1-\alpha}\}
 \quad\text{in }D_{1/2}.
\]
\end{theorem}
\endgroup

To prove the theorem, we first verify the viscosity inequalities and
the tail bound needed for the Harnack and linearization argument of
Caffarelli, Roquejoffre and Savin \cite[Lemmas~6.9--6.11]{ref8}.
This argument gives convergence of the vertically dilated boundaries
to a graph solving a linear equation.

\begin{lemma}\label{visclimit}
Let $k_j\to\infty$ and $\eta_j=2^{-k_j\alpha}$. Suppose that $E_j$
satisfies the hypotheses of Theorem~\ref{flatness} with $k=k_j$ and
$\nu_0=e_n$. After passing to a subsequence,
\[
 \Gamma_j=\{(x',x_n/\eta_j):(x',x_n)\in\partial E_j\}
 \longrightarrow\operatorname{graph}v
\]
uniformly on compact sets, where $v\in C(\R^{n-1})$ satisfies
\begin{equation*}
 (-\Delta)^{1/2+s}v=0\quad\text{in }\R^{n-1}.
\end{equation*}
Moreover, $v(0)=0$ and
\begin{equation*}
 |v(x')|\le C(1+|x'|)^{1+\alpha}.
\end{equation*}
\end{lemma}
\begin{proof}
Theorem~\ref{criterion} gives smoothness of
$\partial E_j\cap D_{\kappa_*2^{k_j}}$, where $\kappa_*2^{k_j}\to\infty$.
By this smoothness and stationarity, $H_{2s}[E_j](x)=0$ for every
$x\in\partial E_j\cap D_{\kappa_*2^{k_j}}$, also in the viscosity sense.

With $h_\ell=\eta_j2^{\ell(1+\alpha)}$, the phase inclusions on
$D_{2^\ell}$ and $D_{2^{\ell+1}}$ give, for $0\le\ell<k_j$,
\[
 |\nu_{\ell+1}-\nu_\ell|
 \le C\frac{h_\ell+h_{\ell+1}}{2^\ell}
 \le C\eta_j2^{\ell\alpha}.
\]
Since $\nu_0=e_n$, we have
\[
 |\nu_\ell-e_n|
 \le\sum_{m=0}^{\ell-1}|\nu_{m+1}-\nu_m|
 \le C\eta_j\sum_{m=0}^{\ell-1}2^{m\alpha}
 \le C_\alpha\eta_j2^{\ell\alpha}.
\]
For $1\le R\le2^{k_j}$, choosing $0\le\ell\le k_j$ with
$2^{\ell-1}<R\le2^\ell$ gives
\[
 h_\ell+R|\nu_\ell-e_n|\le C_\alpha\eta_jR^{1+\alpha}.
\]
For almost every $x\in D_R$, the phase inclusions therefore give
\[
 \begin{aligned}
 x_n<-C_\alpha\eta_jR^{1+\alpha}
 &\ \Longrightarrow\ x\cdot\nu_\ell<-h_\ell
 \ \Longrightarrow\ x\in E_j,\\
 x_n>C_\alpha\eta_jR^{1+\alpha}
 &\ \Longrightarrow\ x\cdot\nu_\ell>h_\ell
 \ \Longrightarrow\ x\in E_j^c.
 \end{aligned}
\]
Thus, with $H=\{x_n<0\}$, we obtain
\begin{equation}\label{e113}
 (E_j\triangle H)\cap D_R
 \subset\{|x_n|\le C\eta_jR^{1+\alpha}\}
\end{equation}
for $1\le R\le2^{k_j}$.

For $1\le M<2^{k_j}$, we apply \eqref{e113} on the annuli
\mbox{$\{2^\ell M<|y|\le2^{\ell+1}M\}\cap D_{2^{k_j}}$} for $\ell\ge0$
and estimate directly outside $D_{2^{k_j}}$ to obtain
\[
 \begin{aligned}
 \eta_j^{-1}\int_{M<|y|\le2^{k_j}}
       \frac{|\chi_{E_j}-\chi_H|(y)}{|y|^{n+2s}}\,dy
 &\le C\sum_{\ell\ge0}(2^\ell M)^{\alpha-2s}
 \le CM^{\alpha-2s},\\
 \eta_j^{-1}\int_{|y|>2^{k_j}}
       \frac{|\chi_{E_j}-\chi_H|(y)}{|y|^{n+2s}}\,dy
 &\le C\eta_j^{-1}2^{-2sk_j}
 =C2^{-k_j(2s-\alpha)}.
 \end{aligned}
\]
Adding these two bounds, we obtain
\begin{equation}\label{e114}
 \eta_j^{-1}\int_{|y|>M}
       \frac{|\chi_{E_j}-\chi_H|(y)}{|y|^{n+2s}}\,dy
 \le CM^{\alpha-2s}+C2^{-k_j(2s-\alpha)}.
\end{equation}

The viscosity inequalities and \eqref{e114} allow us to apply the
Harnack iteration for trapped boundaries, see \cite[Lemmas~6.9--6.10]{ref8}.
The dilated boundaries therefore converge locally uniformly to a
continuous graph $v$ with $v(0)=0$, and \eqref{e113} gives
\[
 |v(x')|\le C(1+|x'|)^{1+\alpha}.
\]
For any compact sets $K^-\subset\{(x',t):t<v(x')\}$ and
$K^+\subset\{(x',t):t>v(x')\}$, the phase inclusions give, for all
sufficiently large $j$,
\[
 \{(x',\eta_jt):(x',t)\in K^-\}\subset E_j,\qquad
 \{(x',\eta_jt):(x',t)\in K^+\}\subset E_j^c.
\]\par

We now pass to the linear equation as in \cite[Lemma~6.11]{ref8}.
For a smooth graph $\varphi$ touching $v$ at $x'_0$, Taylor's formula gives
\[
 \int_{|y'|<\delta}
 \frac{|\varphi(x'_0+y')-\varphi(x'_0)-\nabla\varphi(x'_0)\cdot y'|}
      {|y'|^{n+2s}}\,dy'
 \le C\int_0^\delta r^{-2s}\,dr
 =\frac{C}{1-2s}\delta^{1-2s}.
\]
Since the difference quotients $q$ are bounded on each fixed annulus,
we have
\[
 \left|\eta_j^{-1}G_{2s}(\eta_jq)-q\right|
 \le C\eta_j^2|q|^3\longrightarrow0.
\]
For $M>2(1+|x'_0|)$, the tail estimate \eqref{e114}, together with
\[
 \int_{|y'|>M}\frac{|v(x'_0)|}{|x'_0-y'|^{n+2s}}\,dy'
 \le CM^{-1-2s},
\]
bounds the exterior error by
$C(M^{\alpha-2s}+2^{-k_j(2s-\alpha)}+M^{-1-2s})$.
The last integral accounts for the height of the reference half-space.
Since $\alpha<2s<1$, the errors tend to zero as we let $j\to\infty$
and then $\delta\downarrow0$ and $M\to\infty$.
Using graphs touching from above and below, we obtain
$(-\Delta)^{1/2+s}v=0$ in the viscosity sense, which proves the lemma.
\end{proof}

\par\medskip
\begin{proof}[Proof of Theorem~\ref{flatness}]
We take $k_0$ large enough that $\kappa_*2^{k_0}\ge8$.
If the conclusion fails for arbitrarily large $k$, we may choose
counterexamples $E_j$ with $k_j\to\infty$ and $\eta_j=2^{-k_j\alpha}$.
After a rotation, we may assume that $\nu_0=e_n$.
Lemma~\ref{visclimit} and the Liouville theorem
\cite[Proposition~6.7]{ref8} give $v(x')=\ell\cdot x'$,
with $|\ell|\le C(n,s,\alpha)$.
Local uniform convergence then yields
\[
 \sup_{x\in\partial E_j\cap D_{1/2}}
 |x_n-\eta_j\ell\cdot x'|=o(\eta_j).
\]
For the unit normal vector
\[
 \widetilde\nu_j=
 \frac{(-\eta_j\ell,1)}{\sqrt{1+\eta_j^2|\ell|^2}},
\]
we have $|\widetilde\nu_j-e_n|\le C\eta_j$ and, for large $j$,
\[
 \partial E_j\cap D_{1/2}
 \subset\{|x\cdot\widetilde\nu_j|
                 <\eta_j2^{-1-\alpha}\}.
\]
For such $j$, each of the sets
$A_j^\pm=D_{1/2}\cap\{\pm x\cdot\widetilde\nu_j>\eta_j2^{-1-\alpha}\}$
is connected and disjoint from $\partial E_j$.
Since $A_j^\pm$ meets $\{\pm x_n>\eta_j\}$, the original phase inclusions imply
\[
 A_j^-\subset E_j,\qquad A_j^+\subset E_j^c,
\]
which contradicts the choice of $E_j$ and proves Theorem~\ref{flatness}.
\end{proof}

\begingroup

Iterating Theorem~\ref{flatness} gives a smaller height bound at each
dyadic scale and summable changes in the normal vectors.
The next proposition gives the resulting bounds relative to both the
approximating planes and the limiting plane.

\begin{proposition}\label{iteration}
Under the hypotheses of Theorem~\ref{flatness}, there exist
$\nu^{(j)}\in\mathbb S^{n-1}$, $j\ge0$, with $\nu^{(0)}=\nu_0$, such that
\begin{equation}\label{e116}
 \{x\cdot\nu^{(j)}<-\eta2^{-j(1+\alpha)}\}
 \subset E\subset\{x\cdot\nu^{(j)}\le\eta2^{-j(1+\alpha)}\}
 \quad\text{in }D_{2^{-j}},
\end{equation}
and
\begin{equation}\label{e117}
 |\nu^{(j+1)}-\nu^{(j)}|\le C\eta2^{-j\alpha}.
\end{equation}
Moreover, $\nu^{(j)}\to\nu_\infty$, and the same inclusions hold with
$\nu^{(j)}$ replaced by $\nu_\infty$ and height $C\eta2^{-j(1+\alpha)}$.
\end{proposition}
\endgroup

\par\medskip
\begin{proof}[Proof of Proposition~\ref{iteration}]
We argue by induction, setting
\[
 E^{(j)}=2^jE,\qquad k_j=k+j,\qquad
 \eta_j=2^{-\alpha(k+j)}=\eta2^{-j\alpha}.
\]
Suppose that $E^{(j)}$ satisfies the hypotheses of
Theorem~\ref{flatness} with $k_j,\eta_j$.
Since
\[
 2\eta_j2^{(\ell-1)(1+\alpha)}
 =\eta_{j+1}2^{\ell(1+\alpha)}
\]
for $0\le\ell\le k_j+1$, rescaling the improved and preceding slabs
gives the required slabs for $E^{(j+1)}$.
Stationarity is also preserved, and the outer density satisfies
\[
 \Theta_{E^{(j+1)}}(0,2^{k_{j+1}})
 =\Theta_E(0,2^k)\le(1+\varepsilon_*)\theta_{n,s}.
\]
Applying Theorem~\ref{flatness} at each step and scaling back,
we obtain \eqref{e116} and \eqref{e117}. Summing \eqref{e117} yields
\[
 \sum_{i=j}^{\infty}|\nu^{(i+1)}-\nu^{(i)}|
 \le C\eta\sum_{i=j}^{\infty}2^{-i\alpha}
 \le C_\alpha\eta2^{-j\alpha}<\infty.
\]
Thus $\nu^{(j)}$ converges to a unit normal vector $\nu_\infty$,
with~\mbox{$|\nu_\infty-\nu^{(j)}|\le C_\alpha\eta2^{-j\alpha}$}.
Setting $h_j=\eta2^{-j(1+\alpha)}$, we obtain, for $x\in D_{2^{-j}}$,
\[
 |x\cdot(\nu_\infty-\nu^{(j)})|
 \le2^{-j}|\nu_\infty-\nu^{(j)}|\le C_\alpha h_j.
\]
Thus \eqref{e116} implies, almost everywhere in $D_{2^{-j}}$,
\[
 \{x\cdot\nu_\infty<-(1+C_\alpha)h_j\}\subset E,\qquad
 \{x\cdot\nu_\infty>(1+C_\alpha)h_j\}\subset E^c.
\]
These are the required inclusions for $\nu_\infty$.
\end{proof}

\par\medskip
Finally, we prove Theorem~\ref{main}.

\begin{proof}[Proof of Theorem~\ref{main}]
\textit{(i)} Since $p$ is regular, we may choose $r_j\downarrow0$
yielding a tangent half-space at $p$, so Proposition~\ref{tancones} gives
\[
 \Theta_E(p)=\lim_{j\to\infty}\Theta_E(p,r_j)=\theta_{n,s}.
\]
We may therefore choose $R>0$ such that
\[
 D_{2R}(p)\Subset\Omega,\qquad
 \Theta_E(p,R)\le(1+\varepsilon_*)\theta_{n,s}.
\]
By Theorem~\ref{criterion}, the boundary is smooth near $p$ and hence
is a single graph over its tangent plane in a smaller neighborhood.
The tangent half-space at $p$ is therefore unique.

\medskip
\noindent\textit{(ii)} We fix $0<\alpha<2s$, choose
$k\ge k_0(n,s,\alpha)$ and set $\eta=2^{-k\alpha}$.
By phase convergence and Corollary~\ref{bdyconv}, we may choose a
sufficiently small radius $R_0$ from the sequence converging to a tangent
half-space so that
\[
 D_{2R_0}(p)\Subset\Omega,\qquad
 \Theta_E(p,R_0)\le(1+\varepsilon_*)\theta_{n,s},
\]
and $E$ is trapped in $D_{R_0}(p)$ at height $\delta_0R_0$, with
$\delta_0\le2^{-k(1+\alpha)}$.

With $\rho_\alpha=2^{-k}R_0$ and $F=(E-p)/\rho_\alpha$,
the rescaled trapping height is $2^k\delta_0\le\eta$ in $D_{2^k}$,
so the same unit normal vector satisfies all the slab assumptions of
Theorem~\ref{flatness}.
The set $F$ is stationary in $D_{2^{k+1}}$, and
\[
 \Theta_F(0,2^k)=\Theta_E(p,R_0)
 \le(1+\varepsilon_*)\theta_{n,s}.
\]
We may therefore apply Theorem~\ref{flatness} and iterate as in
Proposition~\ref{iteration} to obtain
\[
 \sup_{y\in\partial F\cap D_{2^{-j}}}|y\cdot\nu_j|
 \le\eta2^{-j(1+\alpha)}
\]
and
\[
 |\nu_{j+1}-\nu_j|\le C\eta2^{-j\alpha}.
\]
Scaling back by $\rho_\alpha$ gives \eqref{e006}--\eqref{e007},
and part~\textit{(i)} identifies the limiting unit normal vector as $\nu(p)$.
\begin{samepage}
For $0<r\le\rho_\alpha$, we choose a dyadic radius
$R_j=\rho_\alpha2^{-j}$ with $r\le R_j<2r$ and apply the estimate
relative to $\nu(p)$ on $D_{R_j}(p)$ to obtain
\[
 \sup_{x\in\partial E\cap D_r(p)}|(x-p)\cdot\nu(p)|
 \le C_\alpha\eta R_j(R_j/\rho_\alpha)^\alpha
 \le C_\alpha r(r/\rho_\alpha)^\alpha,
\]
which proves \eqref{e008}.
This completes the proof of Theorem~\ref{main}.
\end{samepage}
\end{proof}


\section*{Acknowledgments}
\begingroup
\emergencystretch=2em
Kelei Wang was supported by the National Key R\&D Program of China
(No.\ 2022YFA1005602) and the National Natural Science Foundation of
China (No.\ 12425108 and No.\ 12221001).

The authors acknowledge the use of AI tools.
The overall proof framework and the main ideas of this paper were
developed by the authors. In particular, the authors proposed combining
the Naber--Valtorta method with a variational blow-up argument to establish
$\varepsilon$-regularity and improvement of flatness, including obtaining
tilt-excess control from $L^2$-approximation estimates. ChatGPT assisted
with proofs of auxiliary estimates and technical lemmas. All mathematical
statements, proofs, and references were independently verified by the
authors. The authors take full responsibility for the contents of the paper.

\par
\endgroup

\end{document}